\documentclass[11pt,reqno,twoside]{amsart}
\usepackage{amsfonts,amsmath,amssymb}
\usepackage{mathrsfs,mathtools}
\usepackage{enumerate}
\usepackage[colorlinks=true, citecolor=black, urlcolor=black, linkcolor=black, pdfborder={0,0,0}]{hyperref}

\usepackage{xcolor}
\usepackage{esint}
\usepackage{graphicx}
\usepackage{bm,enumitem}
\usepackage{commath}
\usepackage{esint}
\usepackage{cases}
\DeclareMathAlphabet{\mathpzc}{OT1}{pzc}{m}{it}
\usepackage[colorlinks=true]{hyperref}
\usepackage[a-1b]{pdfx}
\usepackage{mathtools}
\usepackage{algpseudocode}
\usepackage[scr=boondoxupr]{mathalpha}
\newcommand*{\Lcorner}{%
    \mathchoice%
        {\mathrel{\makebox[7pt][c]{\rule{.4pt}{7.5pt}\rule{5pt}{.4pt}}}}%
        {\mathrel{\makebox[7pt][c]{\rule{.4pt}{7.5pt}\rule{5pt}{.4pt}}}}%
        {\mathrel{\makebox[5.5pt][c]{\rule{.4pt}{5.25pt}\rule{3.5pt}{.4pt}}}}%
        {\mathrel{\makebox[4pt][c]{\rule{.4pt}{3.75pt}\rule{2.5pt}{.4pt}}}}%
}
\usepackage{placeins}
\usepackage{flafter}
\usepackage{mathrsfs}
\usepackage{subfig}
\usepackage{verbatim}
\usepackage[textsize=small]{todonotes}
\definecolor{darkgreen}{RGB}{0,95,0}

\usepackage{lineno}

\numberwithin{equation}{section}

\usepackage[dvips,bottom=1in,right=1in,top=1in, left=1in]{geometry}
\usepackage{thmtools}
\usepackage{cleveref}

\newtheorem{theorem}{Theorem}[section]
\newtheorem{corollary}[theorem]{Corollary}
\newtheorem{definition}[theorem]{Definition}
\newtheorem{lemma}[theorem]{Lemma}

\newtheorem{proposition}[theorem]{Proposition}

\newtheorem{remark}[theorem]{Remark}
\newtheorem{example}{Example}
\crefformat{equation}{(#2#1#3)}

\renewcommand{\div}{\mathrm{div}}

\newcommand\weak{\stackrel{\mathclap{\normalfont \ast}}{\rightharpoonup}}

\def\ep{\epsilon}

\usepackage{graphicx}


	\title{An Optimization Problem (and its Dual) on Divergence-Measure Fields with Measure Data } \thanks{This work is supported by NSF grant DMS-2012391.}

\begin{document}



	\author{Nicholas Chisholm}  \author{Carlos N. Rautenberg}
	\address{N. Chisholm, and C.N. Rautenberg. Department of Mathematical Sciences and the Center for Mathematics and Artificial Intelligence (CMAI), George Mason University, Fairfax, VA 22030, USA.}
	\email{nchishol@gmu.edu, crautenb@gmu.edu}

	\begin{abstract}
In this paper, we study two main problems. We consider a stationary variational problem related to Prigozhin's gradient-constrained model for sandpile growth, and motivated by a canonical example involving the Dirac delta, we expand the class of admissible sources to arbitrary Borel measures. Then, using a Rockafellar--Fenchel duality framework, we determine its pre-dual, an optimization problem posed over vector measures whose divergence is a measure. Finally, we establish the stability of both problems with respect to weak perturbations of the
        measure data, with explicit rates in terms of a flat (Kantorovich--Rubinstein) norm.
\end{abstract}


	\maketitle
	\tableofcontents

\section{Introduction}

The paper concerns two related main problems of interest involving measures.  Throughout the paper we assume that $\Omega \subset \mathbb{R}^N$ for $N\in \mathbb{N}$ is open and bounded with a Lipschitz boundary $\partial\Omega$, and $\lambda
	\in \mathrm{M}(\Omega)$, the space of Borel measures with bounded total variation. Further, we consider a fixed $\gamma>0$,
and assume that $1\leq p,q\leq +\infty$ and they are H\"{o}lder conjugate of each other, that is, $1/p+1/q=1$. Then, we consider two optimization problems, Problem \eqref{eq:Pprime} and \eqref{meas:prob4}.

\begin{definition}[\textsc{Problem }\eqref{eq:Pprime}]
  Consider
	\begin{align}\notag
		&\mathrm{Minimize }\quad\: \frac{1}{2}\int_{\Omega} | u(x) |^2 \,
		\mathrm{d} x - \int_{\Omega} u(x) \, \mathrm{d} \lambda(x)\quad \mathrm{over }\:\: u\in H_0^{1}(\Omega) \\ \label{eq:Pprime}\tag{$\mathbb{P}^*$}
		&\mathrm{subject\: to }\quad u\in \mathbf{K}_q
	\end{align}
where
\begin{equation*}
	\mathbf{K}_q:=\{ w\in H_0^{1}(\Omega): |\nabla w|_{q} \le \gamma  \text{ a.e. in } \Omega\}.
\end{equation*}
\end{definition}
\noindent Above, $H_0^1(\Omega)$ is the Sobolev space of functions in $L^2(\Omega)$ with weak derivatives in $L^2(\Omega)^N$ and functions vanishing in the sense of the trace in $\partial \Omega$, and $|\cdot|_q$ is the $q$-norm on $\mathbb{R}^N$. A few words are in order concerning the previous problem. Note that if $u \in H_0^{1}(\Omega)$ and $|\nabla u(x) |_{q} \le \gamma$ a.e. in $\Omega$ then $u\in W^{1,\infty}(\Omega)$  and  $u\in C_b(\Omega)$ (more precisely, $u$ has a Lipschitz representative in $C(\overline{\Omega})$ vanishing on $\partial\Omega$) so that $\int_{\Omega} u(x) \, \mathrm{d} \lambda(x)$ is well defined, and hence the objective is finite at every point of $\mathbf{K}_q$. Next, we state the following associated problem
\begin{definition}[\textsc{Problem} \eqref{meas:prob4}]
Consider
	\begin{equation} \label{meas:prob4}
		\begin{aligned}
		&\mathrm{Minimize }\quad \frac{1}{2} \int_{\Omega} \left| \mathrm{div}\, \bm{\mu} - \lambda \right|^2 \, \mathrm{d}x  + \gamma \| \bm{\mu} \|_{\mathrm{M}_p} \\
		&\mathrm{over }  \qquad\quad\bm{\mu} \in \mathrm{DM}(\Omega)
		\end{aligned}
        \tag{$\mathbb{P}$}
	\end{equation}
\end{definition}
\noindent where $\mathrm{DM}(\Omega)$ (see \Cref{def:DM}) is the subspace of $\mathrm{M}(\Omega)^N$ of vector-valued measures $\bm{\mu}$ (or divergence-measure fields) for which their weak divergences $\div \bm{\mu}$ is a measure in $\mathrm{M}(\Omega)$, $\| \bm{\mu} \|_{\mathrm{M}_p}$ is total variation norm (associated to the $p$-norm) defined in \eqref{def:MpTV}. Further, we assume that the objective equals $+\infty$ if $\mathrm{div}\, \bm{\mu} - \lambda \notin L^2(\Omega)$.

A few words are in order concerning Problems \eqref{eq:Pprime} and \eqref{meas:prob4}. Both problems arise in the study of the growth of granular cohesionless materials and are thoroughly described in \Cref{sec:formal}. While existence and uniqueness of solutions to \eqref{eq:Pprime} is rather direct to prove, the existence proof for \eqref{meas:prob4} requires more care (for example, a form of surjectivity of divergence operator obtained in \Cref{sec:Mdiv} is required); both are studied in \Cref{sec:Problems}. Formally, it can be shown quite directly \eqref{eq:Pprime} and \eqref{meas:prob4} are related via Rockafellar-Fenchel duality (this is sketched in \Cref{sec:formal}); however, a rigorous proof of this fact is highly technical and requires machinery from geometric measure theory and optimal transport; this is all established in \Cref{sec:Duality}.

The purpose of the paper is severalfold:

\begin{itemize}
	\item[$\mathrm{(i)}$] To \emph{study the well-posedness of Problem \eqref{eq:Pprime} and \eqref{meas:prob4} together with the equation $\div \bm{\Lambda}=\lambda$ where $\lambda$ is a Borel measure}. The latter leads to establishing the surjectivity of the divergence operator on required spaces and a key ingredient of the well-posedness result.

	\item[$\mathrm{(ii)}$] To \emph{show that the Rockafellar-Fenchel dual to Problem \eqref{meas:prob4} is Problem \eqref{eq:Pprime} and that strong duality holds}. This leads to the fact that if $u^*$ is the solution to  Problem \eqref{eq:Pprime} and if $\bm{\mu}^* $ is a solution to Problem \eqref{meas:prob4}
	   \begin{equation*}
            u^*=\lambda-\div\:\bm{\mu}^* \qquad \text{and} \qquad \int_\Omega u^* \dif \,(\div \bm{\mu}^*) = \gamma \|\bm{\mu}^*\|_{\mathrm{M}_p}.
        \end{equation*}
        The duality result hinges on characterization of specific subspaces of the dual space $\mathrm{M}(\Omega)^*$ and techniques from optimal transport.

     \item[$\mathrm{(iii)}$] To \emph{study the stability of solutions to  Problems \eqref{meas:prob4} and \eqref{eq:Pprime} with respect to weak perturbations on the measure $\lambda$}. This is done by introducing the appropriate flat norm for the problem, and connecting the optimal transport results together with the Rockafellar-Fenchel duality ones.
\end{itemize}

The rest of the paper is organized as follows. In \Cref{sec:formal} we motivate the main problems by means of Prigozhin's model for sandpile growth. In \Cref{sec:prelim}, definition of the function and measure spaces of interest, together with the basic topologies on them, are given. The spaces of vector measures with measure divergences (or divergence-measure fields) are given in \Cref{sec:Mdiv} where the divergence operator is proven to be surjective in our desired setting. Well-posedness of problems \eqref{eq:Pprime} and \eqref{meas:prob4} is given in \Cref{sec:Problems}, and its relationship via Rockafellar-Fenchel duality is provided in \Cref{sec:Duality}. Finally, stability of solutions is given in \Cref{sec:stability}.

\subsection{Formal Problem Motivation and Previous Results} \label{sec:formal}

We start by considering Prigozhin's model for sandpile growth; see \cite{MR3082292,Prigozhin1996,prigozhin_1996_variational,Prigozhin1994}.
Let $(t, x)\mapsto u(t, x)$ be the time-dependent pile growth of a cohesionless granular material  on a domain $\Omega \subset \mathbb{R}^2$ with $x \in \Omega$
and $t \in [0,T]$
that is characterized by an angle of repose $\alpha$: the steepest angle at which a pile of material does not slide nor collapse.  The parameter $\alpha$ is material dependent: the angle of repose of corn is approximately
$20^\circ$ compared to $45^\circ$ for gravel.
Let $\partial \Omega$
denote the topological boundary of $\Omega$ and suppose
that $u \vert_{\partial \Omega} = 0$ so that material escapes without restriction at the boundary. Denote the vertical
supporting surface by $u_0$ and the density of the source of material by $(t, x)\mapsto \lambda(t, x)$. According to Prigozhin's model for sand pile growth, the evolution of the pile
height $u$ obeys a conservation law,
\begin{equation} \label{consev-law}
	\partial_{t} u + \nabla \cdot \mathbf{q} = \lambda,
\end{equation}
where $\mathbf{q}$ is the horizontal projection
of the material flux in the pile's surface layer.
Prigozhin showed in \cite{Prigozhin1986} that under certain simplifying assumptions, if $|\nabla u_0|_2\leq\tan(\alpha)$ then an equivalent way to represent the evolution
of the pile surface $u$ is the variational inequality,
\begin{equation} \label{eqn_QVI}
	\text{Find } u \in \mathbf{K}_2 \quad:\quad \langle \partial_t u  - \lambda ,  v- u \rangle
	\ge 0 , \quad\,\quad \forall v \in \mathbf{K}_2
\end{equation}
with $\mathbf{K}_2 = \{ w  \in V : |\nabla w |_2 \le \tan(\alpha)\}$ where $V$ is some appropriate space of weakly differentiable functions with zero boundary conditions. The pairing notation $ \langle \cdot, \cdot \rangle$ is required because $\lambda$ and  $\partial_t u $ may be highly irregular objects (measures) and not exactly functions (in the latter case the pairing reduces to an inner product). Prigozhin's model extends further; in fact, in the case that $|\nabla u_0|>\tan(\alpha)$ on a reasonable large set, then the problem becomes highly non-convex and non-smooth; these kind of problems are called quasi-variational
inequalities; see \cite{Prigozhin1986,Prigozhin1996a,MR3082292,Alphonse_2019,menaldi2021some} and references therein. The model admits other generalizations, for example, it is known that the angle of repose is gravity dependent and the bulk movement of piles can be modeled via advection \cite{hintermuller_rautenberg_strogies_2019dissipative,kroner2023existence} and the gradient constraint may be considered in a distributional sense; see \cite{antil2022nondiffusive}.

A particular example that serves as a form of validation for the model is the following.
Let $0$ be an interior point of $\Omega$ and suppose
that $\lambda = \lambda_0 \delta(x)$ where $\delta$
is Dirac's delta. It can be shown that the solution to \eqref{eqn_QVI} is given (in polar coordinates) by
\begin{equation} \label{priz_delta}
	u(r,t) = \gamma \, \max(R(t) - r ,0)
\end{equation}
where $R(t) = \big(3 \lambda_0 t/ (\pi \gamma)\big)^{1/3}$ and  $\gamma=\tan(\alpha)$,
and $t\in (0,T^*)$ where $T^*$ is determined as the time the growing cone touches the boundary, that is,  smallest $t$ such that $\overline{\mathrm{supp}\, u(\cdot,t)}\cap \partial \Omega \neq \emptyset$.  It is natural to try to understand behavior of the model for general measures $\lambda$. We consider this initially by means of time semi-discretization of the model.

Under the flat supporting surface $u_0\equiv 0$ assumption, we allow a general norm $|\cdot|_q$ on $\mathbb{R}^N$, $1\le q\le +\infty$, in the slope constraint, so that in $\mathbf{K}_q=\{ w\in H_0^{1}(\Omega): |\nabla w|_{q} \le \gamma \text{ a.e. in } \Omega\}$, Prigozhin's isotropic model corresponds to $q=2$, while other choices of $q\in [1,+\infty]$ describe anisotropic slope constraints: This is observed on special kind of materials and relates to their grain geometry and packing structure. In particular, non-spherical superellipsoidal grains (tablets, lentils, or rounded gravel) show that rotational interlocking and contact-normal anisotropy produce direction-dependent critical slopes modeled by intermediate $q$-norms.

Let $t_k=k\tau$, $k=0,\dots,M$, with $\tau=T/M$, and denote by $\bar\lambda^k$ the average source on $(t_{k-1},t_k]$. The implicit Euler scheme for \eqref{eqn_QVI} reads: Given
\begin{equation*}
	\bar\lambda^k:=\frac{1}{\tau} \int_{t_{k-1}}^{t_k}\lambda(t)\dif t
\end{equation*}
and $u^{k-1}\in\mathbf{K}_q$, find $u^k\in\mathbf{K}_q$ such that
\begin{equation}\label{eq:implicitEuler}
	\Big\langle \frac{u^k-u^{k-1}}{\tau}-\bar\lambda^k ,\, v-u^k\Big\rangle\ge 0 \qquad \forall\, v\in\mathbf{K}_q.
\end{equation}
Every element of $\mathbf{K}_q$ is Lipschitz and vanishes on $\partial\Omega$, so the pairing in \eqref{eq:implicitEuler} is meaningful even when $\bar\lambda^k$ is a measure. Multiplying by $\tau$ and collecting the data into $\lambda^k:=u^{k-1} +\tau\,\bar\lambda^k,$
the inequality \eqref{eq:implicitEuler} becomes a necessary and sufficient condition for the problem
\begin{equation}\label{eq:p1}
\min _{u\in \mathbf{K}_q}\frac12\int_\Omega|u|^2\dif x-\int_\Omega u\dif\lambda^k.
\end{equation}
 The data $\lambda^k$ are, in general, genuine measures and a concrete reason to consider arbitrary finite Borel measures as data. The model arises from the conservation law \eqref{consev-law}, which \eqref{eqn_QVI} encodes only implicitly. Discretizing \eqref{consev-law} in the same way, with $\mathbf{q}^k$ the flux at time $t_k$, gives $u^k-u^{k-1}+\tau\,\nabla\cdot\mathbf{q}^k=\tau\bar\lambda^k$, that is,
\begin{equation}
	u^k=\lambda^k-\div\bm{\mu}^k, \quad \text{ for }\quad   \bm{\mu}^k:=\tau\,\mathbf{q}^k .
\end{equation}
At the formal level, this is precisely the extremality relation linking the solution $u^k$ with data $\lambda^k$ to the solutions flux related variable $\bm{\mu}^k$. Moreover, a second extremality relation is the statement that $\bm{\mu}^k=m\,\bm{\xi}^k$ with $\bm{\xi}^k\in\partial|\cdot|_q(-\nabla u^k)$ (i.e., $|\bm{\xi}^k|_p\le1$ and $-\nabla u^k\cdot\bm{\xi}^k=|\nabla u^k|_q$) for some unknown function $m$ with $m\ge 0$ and $m=0$ where $|\nabla u^k|_q<\gamma$; only in the isotropic case $q=2$ does this reduce to $\bm{\mu}^k=-(m/\gamma)\nabla u^k$. In other words, material flows in the direction of steepest descent (measured in the norm $|\cdot|_q$) and only where the pile is at the critical slope, which is Prigozhin's constitutive law for the flux \cite{Prigozhin1994}. In fact, proceeding with this digression formally, we can identify that $\bm{\mu}^k$ is an associated solution to the problem
\begin{equation}\label{eq:p2}
	\min_{\bm{\mu}}\frac{1}{2} \int_{\Omega} | \mathrm{div}\, \bm{\mu} - \lambda^k |^2 \, \mathrm{d}x  + \gamma \int_\Omega \dif| \bm{\mu} |_p
\end{equation}
over some appropriate space of measures for $\bm{\mu}$. The flux need not be a square integrable vector field. In the cone solution \eqref{priz_delta} for $N=2$, conservation of mass forces $|\mathbf{q}(\mathbf{x})|\sim \lambda_0/(2\pi|\mathbf{x}|)$ near the source, so $\mathbf{q}\notin L^2(\Omega)^2$ and $\div\mathbf{q}$ has a Dirac part. This motivates seeking the flux in the space $\mathrm{DM}(\Omega)$ of vector measures with measure-valued divergence.

The main aspect of this paper is the rigorous analysis, derivation, and perturbation analysis of both of the problems \eqref{eq:p1} and \eqref{eq:p2}, which are defined in Problem \eqref{eq:Pprime} and \eqref{meas:prob4}. This includes its duality relationship and the connection to optimal transport problems.

	\subsection{Notation and Preliminaries} \label{sec:prelim}

	As stated before, $\Omega$ is an open bounded subset of $\mathbb{R}^N$ with $N\in\mathbb{N}$
    with a Lipschitz boundary $\partial\Omega$. We denote by $L^p(\Omega)$ to the usual Lebesgue spaces of $p$-integrable functions, and denote its associated norm as $f\mapsto \|f\|_{L^p}$; in the case of $p=2$, we denote the inner product of two functions $f,g$ in $L^2(\Omega)$ as $(f,g):=\int_{\Omega}fg\dif x$ where $\dif x$ denotes the usual Lebesgue measure. Further, we denote by $W^{1,p}(\Omega)$ to the Sobolev space of $L^p(\Omega)$ functions with weak partial derivatives in $L^p(\Omega)$ as well, and endowed with the norm $f\mapsto \|f\|_{L^p}+\|\nabla f\|_{L^p}$ where $\nabla f$ is the weak gradient of $f$. Finally, $W_0^{1,p}(\Omega)$ is the subspace of $W^{1,p}(\Omega)$ of functions vanishing at the boundary in the sense of the trace and endowed (by virtue of the Poincar\'{e} inequality) by $f\mapsto \|\nabla f\|_{L^p}$; see \cite{adams_fournier_2003}.

    Let $\mathcal{B}(\Omega)$ be the Borel $\sigma$-algebra on $\Omega$. Elements of $\mathcal{B}(\Omega)$  are \textit{Borel sets}. The sets of all finite real-valued and $\mathbb{R}^N$-valued measures on $\mathcal{B}(\Omega)$ with $N\in\mathbb{N}$
    are $\mathrm{M}(\Omega)$ and $\mathrm{M}(\Omega)^N$, respectively. An element $\sigma \in \mathrm{M}(\Omega)$ is \textit{positive}
	if $\sigma(B)\geq 0$ for every $B \in \mathcal{B}(\Omega)$ and
    $\mathrm{M}^{+}(\Omega)$ denotes the set of all positive measures
	on $\mathcal{B}(\Omega)$. The \textit{total variation}
	of a measure $\bm{\mu} \in \mathrm{M}(\Omega)^N$ with $p\in [1,+\infty]$ is
	the uniquely defined measure $|\bm{\mu}|_p \in \mathrm{M}^{+}(\Omega)$ that satisfies
	\begin{equation}\label{tv_dual}
		|\bm{\mu}|_p( B ) =
		\sup \left\{ \sum_{i = 1}^{\infty} |\bm{\mu}(B_i)|_p  :
		B = \bigcup_{i = 1 }^{\infty } B_i, \text{ with } B_i \text{ disjoint}  \right\} \quad \text{for all} \quad B \in \mathcal{B}(\Omega),
	\end{equation}
	where $|\bm{\mu}(B_i)|_p$ is the $p-$norm of the vector  $\bm{\mu}(B_i)\in \mathbb{R}^N$; see \cite{abm14}. Recall that $\mathrm{M}(\Omega )^N$ is a Banach space under the total variation norm:
	\begin{equation}\label{def:MpTV}
		\| \bm{\mu} \|_{\mathrm{M}_p} := |\bm{\mu}|_p(\Omega),
	\end{equation}
	which is sometimes also denoted as $\| \bm{\mu} \|_{\mathrm{M}_p(\Omega)^N}$. In the case that $N=1$, then we denote $\| \mu \|_{\mathrm{M}}$ its total variation norm.

	Note also that the total variation allows the following representation via  duality  pairings
	\begin{equation}\label{eq:TVmu}
		|\bm{\mu}|_p (\Omega) = \sup
		\{ \langle \bm{\mu} , \phi \rangle
		: \phi \in C_c( \Omega)^N  , | \phi(x) |_q \le 1 \text { for all } x\in \Omega\},
	\end{equation}
    where $q$ is the H\"{o}lder conjugate of $p$ and the pairing in \eqref{eq:TVmu} between $\bm{\mu}$ and $\phi$ is given by
	\begin{equation*}
		\langle \bm{\mu} , \phi \rangle=\int_{\Omega} \phi\cdot  \dif \bm{\mu}:=\sum_{i=1}^N\int_{\Omega} \phi_i \dif \mu_i,
	\end{equation*}
	with $\phi=\{\phi_i\}_{i=1}^N$ and $\bm{\mu}=\{\mu_i\}_{i=1}^N$
   the expression \eqref{eq:TVmu} is a norm on $\mathrm{M}(\Omega)^N$ since $\mathrm{M}(\Omega)$ is the dual of $C_0(\Omega)$, the closure of $C_c(\Omega)$ in the supremum norm {(see Section 2.4 in \cite{abm14})}.
    One may exchange the space of continuous functions vanishing at the boundary,
    $C_0(\Omega)$, for $C_c(\Omega)$ in \eqref{eq:TVmu} above without changing
    the value of the supremum.  A direct duality result associated to H\"{o}lder's inequality provides that
\begin{equation*}
    \left|\int_{\Omega} \phi\cdot  \dif \bm{\mu}\right|\leq \int_{\Omega} |\phi|_q\,\dif |\bm{\mu}|_p
\end{equation*}
for all $\bm{\mu} \in \mathrm{M}(\Omega)^N$ and  $\phi \in C_b(\Omega)^N$, where $C_b(\Omega)$ is the set of continuous and bounded functions on $\Omega$.

We say a sequence $\{\bm{\mu}_n\}$ in $\mathrm{M}(\Omega)^N$ converges to $\bm{\mu}\in \mathrm{M}(\Omega)^N$ \emph{strongly} or ``in norm" if
	\begin{equation*}
		\| \bm{\mu}_n - \bm{\mu} \|_{\mathrm{M}_p} \to 0
	\end{equation*}
	as $n\to\infty$ and we write $\bm{\mu}_n \to \bm{\mu}$. The \textit{weak} and \textit{narrow} topologies on $\mathrm{M}(\Omega)^N$ are
     also of considerable interest for the present application and are defined next:
	\begin{definition}[\textsc{Weak Convergence in $\mathrm{M}(\Omega )^N$}]\label{def:Weak}
	Let $\{\bm{\mu}_n\}$ be a sequence of measures in
	$\mathrm{M}(\Omega)^N$ with $\bm{\mu}\in \mathrm{M}(\Omega)^N$.
	If
	\begin{equation*}
		\int_{\Omega} \phi \cdot \mathrm{d} \bm{\mu}_n
		\to \int_{\Omega} \phi \cdot \mathrm{d} \bm{\mu}
        \quad \text{for all  $\phi
	\in C_0( \Omega )^N$}
	\end{equation*}
	as $n\to\infty$,  $\{\bm{\mu}_n\}$ converges \emph{weakly} to $\bm{\mu}$
    and we write $		\bm{\mu}_n\rightharpoonup \bm{\mu}.$
	\end{definition}
    	\begin{definition}[\textsc{Narrow Convergence in $\mathrm{M}(\Omega )^N$}]\label{def:NW}
	Let $\{\bm{\mu}_n\}$ be a sequence of measures in
	$\mathrm{M}(\Omega)^N$ with $\bm{\mu}\in \mathrm{M}(\Omega)^N$.
	If for all bounded continuous functions $\phi \in C_b(\Omega)^N$
	\begin{equation*}
		\int_{\Omega} \phi \cdot \mathrm{d} \bm{\mu}_n
		\to \int_{\Omega} \phi \cdot \mathrm{d} \bm{\mu}
	\end{equation*}
	as $n\to\infty$,  $\{\bm{\mu}_n\}$ converges \emph{narrowly} to $\bm{\mu}$
    and we write $\bm{\mu}_n \stackrel{\mathrm{nw}}{\longrightarrow} \bm{\mu}.$
	\end{definition}

    It should be noted that norm convergence implies narrow convergence, and the latter implies weak convergence; hence the hierarchical chain of implications
    \begin{equation*}
        \text{Norm }\quad \Longrightarrow \quad \text{ Narrow }\quad \Longrightarrow\quad \text{ Weak},
    \end{equation*}
    or 
    \begin{equation*}
        \bm{\mu}_n \to \bm{\mu}\quad \Longrightarrow \quad \bm{\mu}_n \stackrel{\mathrm{nw}}{\longrightarrow} \bm{\mu}\quad \Longrightarrow\quad \bm{\mu}_n\rightharpoonup \bm{\mu}.
    \end{equation*}

\section{Vector Measures with Divergences and Surjectivity of the $\div $ Operator} \label{sec:Mdiv}

In this section, we consider a subset of vector valued measures in $\mathrm{M}(\Omega)^N$ with $\Omega\subset \mathbb{R}^N$ that admit a weak divergence that is defined as a
measure in $\mathrm{M}(\Omega)$ or that can be identified as a function in $L^p(\Omega)$.
The reader is referred to work of Chen and Frid \cite{chen1999divergence,chen2003extended,chen2001theory}, \v{S}ilhav\'{y} \cite{vsilhavy2008divergence,silhavy2} for the seminal work on vector fields with generalized divergences and extensions, and the current authors previous work in \cite{chisholm2024convergence} for recent advances in this vein.
\begin{definition}
\label{def:DM}
	We define  $\mathrm{DM}(\Omega)$ as the set of all  $\bm{\mu} \in \mathrm{M}(\Omega)^N$ for which there exists a measure $\sigma\in \mathrm{M}(\Omega)$ such that
		\begin{equation} \label{eq:divm}
		\int_{\Omega} \nabla \phi \cdot \mathrm{d} \bm{\mu}
		= - \int_{\Omega} \phi \:\mathrm{d} \sigma
		\qquad \forall \phi \in C_c^{\infty}(\Omega).
		\end{equation}
We define $\sigma$ to be the \emph{divergence of} $\bm{\mu}$ and denote
\begin{equation*}
	\mathrm{div}\, \bm{\mu} :=\sigma.
\end{equation*}
\end{definition}

The subset $\mathrm{DM}(\Omega)$ of $\mathrm{M}(\Omega)^N$ is then a linear space and can be  defined as
\begin{equation}\label{eq:defDM}
		\mathrm{DM}(\Omega):= \{ \bm{\mu} \in \mathrm{M}(\Omega)^N: \mathrm{div}\, \bm{\mu} \in \mathrm{M}(\Omega) \},
\end{equation}
which is a Banach space when endowed with the norm
\begin{equation*}
	\| \bm{\mu} \|_{\mathrm{DM}(\Omega)} := \| \bm{\mu} \|_{\mathrm{M}_p(\Omega )^N} + \|\mathrm{div}\, \bm{\mu}\|_{\mathrm{M}(\Omega )}.
\end{equation*}
A common example associated to the Dirac delta is the following.

		\begin{example}
		Consider  the gradient of the Newton-Coulomb potential, that is, let $\bm{g}(x) = N^{-1}\omega_N^{-1} x/|x|_2^N$, where $\omega_N$ is the volume of the $N$-dimensional unit ball in $\mathbb{R}^N$ and define the measure $\bm{p} = \bm{g}\, \mathrm{d} x$.
		Then, $\bm{p} \in \mathrm{DM}(\Omega)$ and if $0\in \Omega$, then
		$\div \, \bm{p} = \delta_0$, the Dirac
		delta measure centered at zero. In the case that $0\notin \Omega$, then
		$\div \, \bm{p} = 0$. Further, a simple translation of $\bm{g}$ to $x_1$ leads to a  $\div \, \bm{p} = \delta_{x_1}$.
	\end{example}

Finally, we consider the question if all measures in $\mathrm{M}(\Omega)$  are representable by the divergence of a measure in $\mathrm{DM}(\Omega)$. Similar questions to this one have been tackled by Bourgain and Brezis, see \cite{div-brezis}. The positive answer in our case is  built on a duality argument as we see next.

\begin{theorem}\label{prop:divsurj}
The divergence operator
\begin{equation*}
    \div : \mathrm{DM}(\Omega) \to \mathrm{M}(\Omega)
\end{equation*}
is surjective. That is, for every $\lambda \in \mathrm{M}(\Omega)$, there exists $\bm{\Lambda} \in \mathrm{DM}(\Omega)$ such that
\begin{equation*}
 \div \bm{\Lambda} = \lambda
\end{equation*}
and further there exists $D=D(\Omega,p)>0$ for which
\begin{equation*}
\|\bm{\Lambda}\|_{\mathrm{M}_p} \le D \|\lambda\|_{\mathrm{M}}.
\end{equation*}

\end{theorem}

\begin{proof}
Define the linear subspace
\begin{equation*}
    V(\Omega) := \left\{ \nabla \varphi : \varphi \in C_c^\infty(\Omega) \right\} \subset C_0(\Omega)^N,
\end{equation*}
and note that since $\Omega$ is a bounded domain, there exists $D=D(\Omega)$ such that  for any $\varphi \in C_c^\infty(\Omega)$, we observe the Poincar\'{e} inequality:
\begin{equation}
\norm{\varphi}_{L^\infty} \le D \norm{\nabla \varphi}_{L_q^{\infty}} \qquad \text{for all } \varphi \in C_c^\infty(\Omega),
\end{equation}
where $\norm{\nabla \varphi}_{L_q^{\infty}}=\sup_{x\in \Omega}|\nabla \varphi|_q$. In fact one may take $D=\sup_{x\in\Omega}\mathrm{dist}_p(x,\mathbb{R}^N\setminus\Omega)$ (the inradius of $\Omega$ measured in $|\cdot|_p$), since $\varphi$ extended by zero satisfies $|\varphi(x)-\varphi(y)|\le\|\nabla\varphi\|_{L^\infty_q}|x-y|_p$ for all $x,y\in\mathbb{R}^N$; this constant is sharp in view of \Cref{lem:flat} and \Cref{rem:stability}. This implies that the map $\varphi \mapsto \nabla \varphi$ is injective on $C_c^\infty(\Omega)$ and hence for a given $\lambda \in \mathrm{M}(\Omega)$, the linear functional $L : V(\Omega) \to \mathbb{R}$ defined by
\begin{equation*}
    L(\nabla \varphi) := -\int_\Omega \varphi \, \dif \lambda, \qquad \varphi \in C_c^\infty(\Omega),
\end{equation*}
is well-defined. Due to the Poincar\'{e} inequality, we observe that
\begin{equation*}
\abs{L(\nabla \varphi)} = \abs{\int_\Omega \varphi \, \dif \lambda} \le \norm{\varphi}_{L^\infty} \|\lambda\|_{\mathrm{M} } \le D \|\lambda\|_{\mathrm{M} } \|\nabla \varphi\|_{L_q^\infty}
\end{equation*}
for all $\nabla \varphi \in V(\Omega)$. Thus, $L$ is bounded on the normed subspace $(V(\Omega), \norm{\cdot}_{L^\infty_q}) \subset C_0(\Omega)^N$ with $\norm{L} \le D \norm{\lambda}_{\mathrm{M} }$.

By the Hahn--Banach Theorem, $L$ extends to a continuous linear functional $\widetilde{L}:C_0(\Omega)^N\to \mathbb{R}$ with $\|\widetilde{L}\| = \|L\| \le D \norm{\lambda}_{\mathrm{M} }$. By the Riesz Representation Theorem, there exists a unique vector-valued Borel measure $\bm{\Lambda} \in \mathrm{M}(\Omega)^N$ with total variation $\|\bm{\Lambda}\|_{\mathrm{M}_p} = \|\widetilde{L}\| \le D \norm{\lambda}_{\mathrm{M} }$ such that
\begin{equation*}
\widetilde{L}(v) = \int_\Omega v \cdot \dif\bm{\Lambda} \qquad \text{for all } v \in C_0(\Omega)^N.
\end{equation*}

Evaluating at $v = \nabla \varphi$ for any $\varphi \in C_c^\infty(\Omega)$ gives
\begin{equation*}
-\int_\Omega \nabla \varphi \cdot \dif\bm{\Lambda} = -\widetilde{L}(\nabla \varphi) = -L(\nabla \varphi) = \int_\Omega \varphi \, \dif\lambda,
\end{equation*}
which means $\div  \bm{\Lambda} = \lambda$. Therefore, $\bm{\Lambda} \in \mathrm{DM}(\Omega)$ and $\div  \bm{\Lambda} = \lambda$.
\end{proof}

Although the previous theorem establishes the surjectivity of the divergence operator between $\mathrm{DM}(\Omega)$ and $\mathrm{M}(\Omega)$, it does not provide a way to represent solutions to $\div \bm{\Lambda}=\lambda$. However, in some cases, the geometry of the problem and the reduction to lower dimensional problems allows for the construction of such solutions as we see next.

	\begin{example}
Let $L_i$ for $i=1,2,\ldots, k$ be oriented line segments in $\mathbb{R}^N$ with endpoints $x^i_{\mathrm{start}}$ and $x^i_{\mathrm{end}}$. We assume that each $L_i$ and its endpoints are in $\Omega$ and let $v_i$ be the vector in $\mathbb{R}^N$ tangent
		to $L_i$ with the same orientation, that is, $v_i=x^i_{\mathrm{end}}-x^i_{\mathrm{start}}$. Let $\lambda$ be given by
		\begin{equation*}
			\lambda= \sum_{i=1}^k |v_i|
			(\delta_{x^i_{\mathrm{start}}} - \delta_{x^i_{\mathrm{end}}})
		\end{equation*}
		where $\delta_{x^i_{\mathrm{start}}}$ and  $\delta_{x^i_{\mathrm{end}}}$ are the Dirac delta measures at the points $x^i_{\mathrm{start}}$ and $x^i_{\mathrm{end}}$, respectively. Then, it is direct to show that $\div \bm{\Lambda}=\lambda$ for the vector valued measure $\bm{\Lambda}$ defined as
		\begin{equation*}
			\bm{\Lambda} = \sum_{i=1}^k v_i \mathcal{H}^1 \Lcorner L_i
		\end{equation*}
		where $\mathcal{H}^1$ is the one dimensional Hausdorff measure. That is $\bm{\Lambda}$ is a weighted restriction of $\mathcal{H}^1$ to the collection of segments $L_i$.

	\end{example}

A generalization of the above can be found in \cite{chisholm2024convergence} and leads to weighted line measures in $\mathrm{DM}(\Omega)$.
	\begin{example}
	   Suppose that $a<b$ and let
	$\psi : (a,b)  \to C\subset \Omega$ be a continuously
	differentiable bijection. Further, suppose that $\psi'(t)\neq 0$ for $t\in (a,b)$ and that $\psi'$ is integrable over $(a,b)$ implying that $C$ is a regular rectifiable curve. Consider that $C$ is parametrized by arc length, that is $|\psi'(t)|=1$ for all $t\in(a,b)$ which leads to $b-a$ being the length of the initial curve $C$. In addition, we assume the domain of $\psi$ can be extended to $[a,b]$ as an injective $C^1$ map and $\psi(a)$ and $\psi(b)$ belong to $\Omega$. Further, let $h:[a,b]\to \mathbb{R}$ be continuously differentiable and define
	\begin{equation*}
		\bm{\Lambda}= (h\psi^{\prime}) \circ \psi^{-1}\:\mathcal{H}^1\Lcorner C.
	\end{equation*}
	Hence, if $\phi \in C_c^{\infty}({\Omega})$ then  we observe that
	\begin{align*}
			\int_{\Omega} \nabla \phi \cdot \, \mathrm{d}\bm{\Lambda} &=
		    \int_a^bh(t)\frac{d}{dt} \phi(\psi(t)) \dif t=h(b)\phi(\psi(b)) - h(a)\phi(\psi(a))-\int_a^bh'(t)\phi(\psi(t))\dif t,
	\end{align*}
	where we have used that $|\psi'(t)|=1$; then, equivalently
		\begin{align*}
			\int_{\Omega} \nabla \phi \cdot \, \mathrm{d}\bm{\Lambda} &= \int_\Omega (h\circ \psi^{-1})\phi\dif \delta_{\psi(b)}-\int_\Omega (h\circ \psi^{-1})\phi\dif\delta_{\psi(a)}-\int_{C}(h'\circ \psi^{-1})\phi \dif \mathcal{H}^1.
	\end{align*}
	It follows that $\bm{\Lambda}\in\mathrm{DM}(\Omega)$ with
	\begin{equation*}
		\div \bm{\Lambda} = \lambda
	\end{equation*}
	where
	\begin{equation*}
		\lambda=h(a)\, \delta_{\psi(a)}-h(b)\, \delta_{\psi(b)}+ h'\circ \psi^{-1}\:\mathcal{H}^1\Lcorner C,
	\end{equation*}
	and  $\lambda\in \mathrm{M}(\Omega)$.
	\end{example}

\section{Basic Properties of Problems \eqref{eq:Pprime} and \eqref{meas:prob4}}\label{sec:Problems}

We now establish the well-posedness of the two main problems of interest Problem \eqref{eq:Pprime} and \eqref{meas:prob4}. The first one corresponds to a class of problems associated to the semi-discretization of Prigozhin's model, and the second one is related to the latter one via duality. Recall that $\Omega \subset \mathbb{R}^N$ is open and bounded with a Lipschitz boundary, and $\lambda
	\in \mathrm{M}(\Omega)$ is arbitrary unless stated otherwise. Further, we denote by $\bm{\Lambda} \in \mathrm{DM}(\Omega)$ to the measure such that
\begin{equation}\label{eq:divL}
 \div \bm{\Lambda} = \lambda
\end{equation}
which is guaranteed by \Cref{prop:divsurj}. As stated before, we consider a fixed $\gamma>0$,
and assume that $1\leq p,q\leq +\infty$ with  $1/p+1/q=1$. Then, recall that Problem \eqref{eq:Pprime} is given by

	\begin{align}\notag
		&\mathrm{Minimize }\quad \mathcal{P}(u)\:\: \mathrm{ over }\:\: u\in H_0^{1}(\Omega)
		\\ \tag{$\mathbb{P}^*$}
		&\mathrm{subject\: to }\quad u\in \mathbf{K}_q
	\end{align}
where
\begin{equation*}
	\mathcal{P}(u) := \frac{1}{2}\int_{\Omega} | u(x) |^2\mathrm{d} x - \int_{\Omega} u(x) \, \mathrm{d} \lambda(x) \qquad \& \qquad  \mathbf{K}_q=\{ w\in H_0^{1}(\Omega): |\nabla w|_{q} \le \gamma  \text{ a.e. in } \Omega\}.
\end{equation*}
As stated in the introduction, if $u \in \mathbf{K}_q$ then $u\in W^{1,\infty}(\Omega)$  and  $u\in C_b(\Omega)$ so that $\int_{\Omega} u(x) \, \mathrm{d} \lambda(x)$ is well defined. Hence, $\mathcal{P}$ is finite at all points of $\mathbf{K}_q$. In fact, we have that
\begin{lemma}\label{meas-exists*}
		Problem \eqref{eq:Pprime} admits a unique solution.

\end{lemma}
\begin{proof}
Let $\{u_n\}$ be an infimizing sequence on $\mathbf{K}_q$; a nonempty ($0\in\mathbf{K}_q$), convex, and closed set, on which $\mathcal{P}$ is bounded below. Since $\{u_n\}$ is uniformly bounded and uniformly Lipschitz, the Arzel\`a--Ascoli theorem yields a subsequence (not relabelled) such that $u_n\to u^*$ in $C(\overline{\Omega})$. Since $\{u_n\}$ is bounded in $H_0^1(\Omega)$ and $\mathbf{K}_q$ is convex and closed, hence weakly closed, a further subsequence converges weakly in $H_0^1(\Omega)$, necessarily to $u^*$; thus $u^*\in\mathbf{K}_q$. Since $u\mapsto \frac12\|u\|_{L^2}^2$ and  $u\mapsto \int_\Omega u\dif\lambda$ are continuous under uniform convergence, $u^*$ is a minimizer. Uniqueness follows from the strict convexity of $u\mapsto\frac12\|u\|_{L^2}^2$.
\end{proof}

Recall also that Problem \eqref{meas:prob4} is given by
\begin{equation}
		\begin{aligned}
		&\mathrm{Minimize }\quad \mathcal{K}(\bm{\mu}) \:\: \mathrm{ over }  \:\:\bm{\mu} \in \mathrm{DM}(\Omega)
		\end{aligned}
        \tag{$\mathbb{P}$}
	\end{equation}
where
    \begin{equation*}
        \mathcal{K}(\bm{\mu}) := \begin{cases}
            \frac{1}{2} \int_{\Omega} \left| \mathrm{div}\, \bm{\mu} - \lambda \right|^2 \, \mathrm{d}x  + \gamma \| \bm{\mu} \|_{\mathrm{M}_p}, \quad &\text{ if }\:\mathrm{div}\, \bm{\mu} - \lambda \in L^2(\Omega)\\
            +\infty, & \text{ otherwise}.
        \end{cases}
    \end{equation*}

A few words are in order concerning Problem \eqref{meas:prob4}. First note that since $\lambda\in \mathrm{M}(\Omega)$, then by \Cref{prop:divsurj} there exists $\bm{\Lambda}\in \mathrm{DM}(\Omega)$ such that $\div \bm{\Lambda}= \lambda$ so that $\mathcal{K}$ always has a feasible point. In particular, $\mathcal{K}(\bm{\mu})$ is finite for all $\bm{\mu}=\bm{\Lambda}+Q$ for $Q\in L^1(\Omega)^N$ with $\div \,Q\in L^2(\Omega)$. Existence of solutions is stated next.

\begin{lemma} \label{meas-exists}
		Problem \eqref{meas:prob4} admits solutions. Further, all solutions have the same divergence.
	\end{lemma}
	\begin{proof}
		We apply the direct method to show the existence of a minimizer $\bm{\mu}^* \in \mathrm{DM}(\Omega)$. Since $\lambda \in \mathrm{M}(\Omega)$, then by  \Cref{prop:divsurj} there exists a $\bm{\Lambda}\in \mathrm{DM}(\Omega)$ such that $\lambda=\mathrm{div}\,\bm{\Lambda}$ so that that is $\mathcal{K}(\bm{\Lambda})<+\infty$. Further note that $\mathcal{K}$ is  bounded below by zero. Thus
		consider an infimizing sequence $\{\bm{\mu}_k\}$ for $\mathcal{K}$. Since $\div \, \bm{\mu}_k - \lambda \in L^2(\Omega)$, their Lebesgue decompositions are given by
		\begin{equation*}
			\mathrm{div}\, \bm{\mu}_k = f_k \dif x + \nu^s \qquad
			\lambda = g \dif x  + \nu^s
		\end{equation*}
        where $f_k$ and $g$ in $L^1(\Omega)$, and $f_k - g \in L^2(\Omega)$ and $\nu^s$ is singular with respect to the Lebesgue measure. Since $\{\bm{\mu}_k\}$ is infimizing for $\mathcal{K}$ we have that
	\begin{equation*}
\mathcal{K}(\bm{\mu}_k) \to M = \inf_{\bm{\mu} \in \mathrm{DM}(\Omega)}\mathcal{K}(\bm{\mu})\leq \mathcal{K}(\bm{\Lambda})<+\infty
	\end{equation*} as $k\to\infty$. Since $\mathcal{K}$ is coercive in $ \mathrm{DM}(\Omega)$, we observe that   for some $C\geq0$, we have that $\|\bm{\mu}_k\|_{\mathrm{M}_p} \le C$ for $k\in\mathbb{N}$. Then it follows from \cite[Proposition 4.2.2]{attouch2014variational}
	that we may extract a subsequence (not relabeled) $\bm{\mu}_k \rightharpoonup \bm{\mu}^*$ in
	$\mathrm{M}(\Omega)^N$. To see that $\bm{\mu}^* \in \mathrm{DM}(\Omega)$, observe
	that since $\| \div \, \bm{\mu}_k - \lambda \|_{L^2}$ is  bounded, we may extract a further subsequence $( \div \, \bm{\mu}_k - \lambda , \varphi)_{L^2} \to
	( a , \varphi)_{L^2}$ for some $a \in L^2(\Omega)$ and all $\varphi \in L^2(\Omega)$. Note that for those $\varphi \in C_b(\Omega)$,
	\begin{align} \label{nw-nw}
		\lim_{k \to \infty}\int_{\Omega} \varphi \, \mathrm{d} \div \bm{\mu}_k - \int_{\Omega} \varphi \, \mathrm{d} \lambda &= \lim_{k\to\infty} ( \div \, \bm{\mu}_k - \lambda, \varphi)_{L^2}
		= \int_{\Omega} a \varphi \, \mathrm{d}x.
	\end{align}
	 Hence, $\div \, \bm{\mu}_k \xrightarrow[]{\mathrm{nw}}
	h := a + \lambda$. To see that $h = \div \bm{\mu}^*$,  consider $\varphi \in C_c^{\infty}(\Omega) $ arbitrary and note that
	\begin{equation} \label{link}
		\int_{\Omega} \nabla \varphi \cdot \, \mathrm{d} \bm{\mu}^*
		 = \lim_{k \to \infty}\int_{\Omega} \nabla \varphi \cdot \,  \mathrm{d} \bm{\mu}_k
		= -\lim_{k\to \infty} \int_{\Omega} \varphi \,\mathrm{d} \, \mathrm{div} \bm{\mu}_k
		=  -\int_{\Omega} \varphi \, \mathrm{d} h;
	\end{equation}
	 then by the definition of the (weak) divergence $h = \div \bm{\mu}^*$. Thus,
     \begin{equation}
         (\div \, \bm{\mu}_k - \lambda)\quad\rightharpoonup \quad(\div \, \bm{\mu}^* - \lambda)
     \end{equation}
     in $L^2(\Omega)$ as $k\to\infty$.

     Due to the weak convergences (in their respective spaces)
	of both $\bm{\mu}_k$ and $\div \, \bm{\mu}_k - \lambda$, we have that
	\begin{equation*}
		 \frac{1}{2}\| \div \, \bm{\mu}^*  - \lambda \|_{L^2}^2 \le \liminf_{k \to \infty} \frac{1}{2}\|\div \, \bm{\mu}_k  - \lambda\|_{L^2}^2 	\quad \text{ and } \quad \| \bm{\mu}^* \|_{\mathrm{M}_p}\leq \liminf_{k\to\infty} \| \bm{\mu}_k \|_{\mathrm{M}_p}.
		 \end{equation*}
	Thus, we have that $\bm{\mu}^*$ is a minimizer to $\mathcal{K
	}$, i.e,
	\begin{equation*}
		\mathcal{K}(\bm{\mu}^*) \le
		\liminf_{k \to \infty} \mathcal{K}(\bm{\mu}_k)
		=\inf_{\bm{\mu} \in \mathrm{DM}(\Omega)}\mathcal{K}(\bm{\mu}).
	\end{equation*}
	Hence, $\bm{\mu}^*$ is a minimizer. Since the first term involving the divergence is strictly convex, the uniqueness of the divergence follows.
	\end{proof}

We proceed next to connect both of the above problems via duality. While tackling the question of existence of solutions to \eqref{meas:prob4} and \eqref{eq:Pprime} is answered rather directly, the mathematical machinery needed to relate both problems by means of Rockafellar-Fenchel Duality seems to require tools of advanced geometric measure theory and optimal transport.

\section{The Rockafellar-Fenchel Duality Relation between Problem \Cref{meas:prob4} and \Cref{eq:Pprime}} \label{sec:Duality}

In what follows, we show that the \textit{Fenchel dual} of Problem \Cref{meas:prob4} above is Problem \Cref{eq:Pprime}.  We start with the definition of the Fenchel-Rockafellar duality concept in question and some basic results associated to it; see for example \cite[Chapter III]{ekeland_temam}.

\begin{definition} \label{fench-def}
	 Let $X$ and $Y$ be Banach spaces with
	 $F : X \to \mathbb{R}\cup\{+\infty\}$ and $G : Y \to \mathbb{R}\cup\{+\infty\}$
	 convex, and proper functionals.
	 Let $A : X \to  Y$ be a continuous linear
	 operator. Then \textsc{Weak Duality} holds
	 \begin{equation*}
		\inf_{ x \in X } F(x) + G(A x )
		\geq \sup_{ u \in Y^* } -F^{*}(A^* u) - G^*(-u).
	 \end{equation*}
	 where $F^*(x^*) = \sup_{x \in X}\langle x, x^* \rangle
	 -F(x)$ is the convex conjugate of $F$ that maps
	 elements of $X^*$ to $\mathbb{R}\cup\{+\infty\}$, $G^*$ is defined analogously and $A^*:Y^*\to X^*$ is the adjoint of $A$. The optimization problem in the right hand side above is called the \textsc{Fenchel-Rockafellar dual} of the optimization problem on the left hand side.
\end{definition}

When equality holds instead of the inequality of \Cref{fench-def}, that is, if
 \begin{equation*}
		\inf_{ x \in X } F(x) + G(A x )
		= \sup_{ u \in Y^* } -F^{*}(A^* u) - G^*(-u).
	 \end{equation*}
we say that \textsc{Strong Duality} holds and that there is no \textsc{Duality Gap}. Provided that the left hand side is finite, strong duality holds if and only if the perturbation function
\begin{equation*}
    h(\rho):= \inf_{ x \in X } F(x) + G(A x +\rho)
 \end{equation*}
 is lower semicontinuous at $\rho=0$; see \cite{ekeland_temam} \cite{attouch2014variational}.

In order to establish the duality relation between \eqref{eq:Pprime} and \eqref{meas:prob4}, consider the following. Define $F : \mathrm{DM}(\Omega) \to
\mathbb{R}$ as
\begin{equation} \label{f-def}
	F(\bm{\mu}) = \gamma \|\bm{\mu}\|_{\mathrm{M}_p},
\end{equation}
and $G : \mathrm{M}(\Omega) \to \mathbb{R}\cup\{+\infty\}$ as
\begin{equation} \label{g-def}
	G(\zeta) = \begin{cases}
		\frac{1}{2}\|\zeta - \lambda\|^2_{L^2} &\quad \text{if $\zeta - \lambda \in L^2(\Omega)$} \\
		\infty &\quad \text{otherwise}
	\end{cases}.
\end{equation}
Note that both $F$ and $G$ are convex,
proper, lower semicontinuous functionals.
Write $A : \mathrm{DM}(\Omega) \to \mathrm{M}(\Omega)$ for the weak divergence operator : $\bm{\mu} \mapsto\div \bm{\mu}$ for $\bm{\mu} \in \mathrm{DM}(\Omega)$.
Both  $F$ and
$G$ are bounded at a point given that  $\lambda =\div \bm{\Lambda}$. In fact, both sides below are finite, since $F(\bm{\Lambda})+G(A\bm{\Lambda})=F(\bm{\Lambda})<\infty$ by \eqref{eq:divL}, and weak duality (which requires no constraint qualification) gives
 \begin{equation} \label{fench-main}
    \inf_{ \bm{\mu} \in \mathrm{DM}(\Omega) } F(\bm{\mu}) + G(A \bm{\mu} )
    \geq  \sup_{ u \in \mathrm{M}(\Omega)^* } -F^{*}(A^* u) - G^*(-u).
 \end{equation}
Note that the Fenchel--Rockafellar theorem \cite[Theorem III.4.1]{ekeland_temam} cannot be invoked here to obtain equality: it requires $G$ to be finite and continuous at a point $A\bm{\mu}_0$ with $F(\bm{\mu}_0)<\infty$, whereas $\mathrm{dom}\,G=\lambda+L^2(\Omega)$ has empty interior in $\mathrm{M}(\Omega)$, so $G$ is continuous nowhere. Strong duality is established directly in \Cref{thm:StrongDual}.
To conclude that the Fenchel
dual of $(\mathbb{P})$ is in fact
$(\mathbb{P}^*)$ it remains to compute
the convex conjugates of
both $F$ and $G$ in \cref{fench-main}
above.

\begin{lemma}
    The convex conjugate of $G$ as defined in \cref{g-def}
    is $G^* : \mathrm{M}(\Omega)^* \to \mathbb{R}\cup\{+\infty\}$
    with
    \begin{equation}\label{eq:G*internal}
        G^*(u) = \frac{1}{2} \| u \|_{L^2}^2 + \int_{\Omega} u \, \mathrm{d}\lambda
    \end{equation}
    provided that $u \in \mathrm{M}(\Omega)^*$ has a continuous bounded
    representative also denoted as $u$, that is, $ \langle u , \mu \rangle_{\mathrm{M}(\Omega)^* , \mathrm{M}(\Omega)}=\int_{\Omega} u \dif \mu$ for all $\mu\in \mathrm{M}(\Omega)$.
\end{lemma}
\begin{proof}
    We compute
    \begin{align*}
	G^*(u) &= \sup_{\mu\in \mathrm{M}(\Omega)} \left\{ \langle u , \mu \rangle_{\mathrm{M}(\Omega)^* , \mathrm{M}(\Omega)}
	 -G(\mu) \right\} \\
	 &= \sup_{ \mu \in \mathrm{M}(\Omega) \atop \mu - \lambda \in L^2(\Omega)} \left\{  \frac{1}{2}\langle 2 u, \mu \rangle_{\mathrm{M}(\Omega)^* , \mathrm{M}(\Omega)}
	- \frac{1}{2}\| \mu - \lambda \|^2_{L^2} \right\} \\ \label{meas}
	&=  \sup_{  f \in L^2(\Omega)} \left\{  \langle  u, f + \lambda \rangle_{\mathrm{M}(\Omega)^* , \mathrm{M}(\Omega)}
	- \frac{1}{2}\|f \|^2_{L^2}\right\} \\
    	&=  \langle u ,\lambda \rangle_{\mathrm{M}(\Omega)^* , \mathrm{M}(\Omega)}   + \sup_{  f \in L^2(\Omega)} \left\{  \langle  u, f \rangle_{\mathrm{M}(\Omega)^* , \mathrm{M}(\Omega)}
	- \frac{1}{2}\|f \|^2_{L^2} \right\} \\
        	&=  \int_{\Omega} u \, \mathrm{d}\lambda   + \sup_{  f \in L^2(\Omega)} \left\{  ( u, f )
	- \frac{1}{2}\|f \|^2_{L^2} \right\}
\end{align*}
where in the final step above we have used that $u$ has a $C_b(\Omega)$ representative. The result in \eqref{eq:G*internal} follows directly.

\end{proof}

Next we state the theorem that characterizes $u\mapsto F^*(A^*u)$. The proof is built from the results that follow the statement of the theorem.

\begin{theorem}\label{thm:charactF}
    Let $F: \mathrm{DM}(\Omega) \to \mathbb{R}$ be
    defined by $F(\bm{\mu}) = \gamma \|\bm{\mu}\|_{\mathrm{M}_p}$.
    Also let $A : \mathrm{DM}(\Omega) \to \mathrm{M}(\Omega)$
    be the  divergence operator such that $A\bm{\mu} = \mathrm{div}\,\bm{\mu}$.
    The convex conjugate $F^*(A^*u)$ is the
    indicator function on the set $\mathbf{K}_q$ which now coicides with
    \begin{equation}
        \mathbf{K}_q = \{ u \in W_0^{1,\infty}(\Omega) : |\nabla u|_q \le \gamma \,\, \text{a.e. in }\Omega\}
    \end{equation}
   in the sense that $F^*(A^*u)=0$ if $u$ acts on $\mathrm{M}(\Omega)$ by integration against an element of $\mathbf{K}_q$, and $F^*(A^*u)=+\infty$ otherwise.
\end{theorem}

A few words are in order concerning the above result. The statement determines that if $u\in \mathrm{M}(\Omega)^*$ and $F^*(A^*u)<\infty$ then $u$ is identified with its restriction $\tilde{u}$ to $L^1(\Omega)\subset \mathrm{M}(\Omega)$ and further $\tilde{u}\in \mathbf{K}_q$ and $u$ acts on $\mathrm{M}(\Omega)$ as $\mathrm{M}(\Omega)\ni\mu\mapsto\int_\Omega \tilde{u}\dif\mu$. Thus, arriving to the result
    \begin{equation*}
        F^*(A^*u) = \sup_{\bm{\mu} \in \mathrm{DM}(\Omega)} \{\langle   A^* u , \bm{\mu} \rangle - \gamma \|\bm{\mu}\|_{\mathrm{M}_p} \} = \begin{cases}
            0 \quad \text{$u \in \mathbf{K}_q$}\\
            \infty  \quad \text{otherwise} .
        \end{cases}
    \end{equation*}

\begin{proof}[Proof of \Cref{thm:charactF}]
    Combine \Cref{lem:yinKF0}, \Cref{lem:yBV}, \Cref{lemma-gammabound},  \Cref{final-fench}, and \Cref{lem:y-integral}.
\end{proof}

We start with the most direct of the results that concerns that the restriction of $u\mapsto F^*(A^*u)$ to $\mathbf{K}_q$ is identically zero.

\begin{lemma}\label{lem:yinKF0}
    If $u \in \mathbf{K}_q$ then $F^*(A^* u) = 0$.
\end{lemma}

\begin{proof}
Assume that $u \in \mathbf{K}_q$. Then, due to \cite[Theorem 1]{MR3306389} (see also \cite{MR3710331})  there exists a sequence $\{u_n\}_{n=1}^{\infty}$ with each $u_n \in C_c^{\infty}(\Omega)$ such that $|\nabla u_n(x)|_q\le \gamma$ for every $x\in\Omega$ and $n$, and $u_n\to u$ uniformly on $\overline{\Omega}$ and $u_n\to u$ in $H_0^1(\Omega)$. Hence $\langle u_n,A\bm{\mu}\rangle\to\langle u,A\bm{\mu}\rangle=\int_\Omega u\dif\,\div\bm{\mu}$ for every $\bm{\mu}\in\mathrm{DM}(\Omega)$.
    With this density result in mind, we
    use the definition of a divergence measure to compute
\begin{align*}
	F^*(A^* u)
   &= \sup_{\bm{\mu} \in \mathrm{DM}(\Omega)}\left\{ \langle   u , A \bm{\mu} \rangle_{  \mathrm{M}(\Omega)^* , \mathrm{M}(\Omega) }
	 - \gamma \| \bm{\mu} \|_{\mathrm{M}_p} \right\} \\
       &= \sup_{\bm{\mu} \in \mathrm{DM}(\Omega)}\left\{ \limsup_{n \to \infty} \, \langle   u_n , A \bm{\mu} \rangle_{  \mathrm{M}(\Omega)^* , \mathrm{M}(\Omega) }
	 - \gamma \| \bm{\mu} \|_{\mathrm{M}_p} \right\} \\
       &= \sup_{\bm{\mu} \in \mathrm{DM}(\Omega)}\left\{ \limsup_{n \to \infty} \, \int_{\Omega}   u_n  \, \mathrm{d} \, \mathrm{div} \,\bm{\mu}
	 - \gamma \| \bm{\mu} \|_{\mathrm{M}_p} \right\} \\
&= \sup_{\bm{\mu} \in \mathrm{DM}(\Omega)}\left\{ \limsup_{n \to \infty} \, - \int_{\Omega}   \nabla u_n  \cdot  \mathrm{d} \bm{\mu}
	 - \gamma \| \bm{\mu} \|_{\mathrm{M}_p} \right\} \\
&\le \sup_{\bm{\mu} \in \mathrm{DM}(\Omega)}\left\{ \limsup_{n \to \infty} \, \int_{\Omega}  | \nabla u_n |_q\:  \mathrm{d} |\bm{\mu}|_p
	 - \gamma \| \bm{\mu} \|_{\mathrm{M}_p} \right\} \\
    &\le 0
\end{align*}
since $|\nabla u_n(x)|_q \le \gamma$ for every $x\in\Omega$ and every $n$. Since
the zero measure is trivially in $\mathrm{DM}(\Omega)$,
$F^*(A^* u) \ge 0$, which implies that
$F^*(A^* u) = 0$.
\end{proof}

The next lemma provides the first characterization of $u\in\mathrm{M}(\Omega)^*$ to $L^1(\Omega)\subset \mathrm{M}(\Omega)$ in the case $F^*(A^* u) < \infty$.

\begin{lemma}\label{lem:yBV}
    If $F^*(A^* u) < \infty$ for $u\in\mathrm{M}(\Omega)^*$, then the restriction of $u$ to the closed subspace $L^1(\Omega)\subset \mathrm{M}(\Omega)$ denoted as $\tilde{u}$ satisfies
    \begin{equation*}
        \tilde{u} \in L^\infty(\Omega)\cap\mathrm{BV}(\Omega),
    \end{equation*}
    that is, in addition to $\tilde{u}$ being essentially bounded, we observe that $\tilde{u}$ is a function of bounded variation, that is
    \begin{equation*}
        \int_\Omega  \tilde{u}\:  \div \phi \, \mathrm{d}x
    \end{equation*}
  is uniformly bounded over all $\phi\in C_c^1(\Omega)^N$ such that $|\phi(x)|_p\leq 1$ for all $x\in \Omega$.
\end{lemma}
\begin{proof}
Assume that $F^*(A^* u) < \infty$. Let
  $\phi \in C_c^1(\Omega)^N$ be arbitrary.
Note that the induced measure $\bm{\mu}_\phi = \phi\: \mathrm{d}x \in \mathrm{DM}(\Omega)$ with
 $\mathrm{div}\, \bm{\mu}_\phi = \div \phi \, \mathrm{d}x$
and $\|\bm{\mu}_\phi\|_{\mathrm{M}_p} = \int_{\Omega} |\phi|_p\, \mathrm{d}x$; see, for example, \cite{vsilhavy2008divergence} and
\cite{Ambrosio}. Note that
\begin{equation*}
    F^*(A^*u) \ge \sup_{\phi \in C_c^1(\Omega)^N} \left\{\langle  u , \div \phi \, \mathrm{d}x \rangle_{  \mathrm{M}(\Omega)^* , \mathrm{M}(\Omega) } - \gamma \int_{\Omega} |\phi|_p\, \mathrm{d}x \right\}.
\end{equation*}

Critically, the restriction of $u\in\mathrm{M}(\Omega)^*$ to the closed subspace $L^1(\Omega)\subset\mathrm{M}(\Omega)$ of absolutely continuous measures with respect to the Lebesgue measure is a bounded linear functional on $L^1(\Omega)$ and is therefore represented by an element of $L^\infty(\Omega)=L^1(\Omega)^*$, which we denote by $\tilde{u}$. Thus, the pairing above is reduced to
 an integral:
\begin{equation*}
    F^*(A^*u) \ge \sup_{\phi \in C_c^1(\Omega)^N} \left\{ \int_\Omega  \tilde{u}\:  \div \phi \, \mathrm{d}x  - \gamma \int_{\Omega} |\phi|_p\, \mathrm{d}x \right\}.
\end{equation*}
Further restricting to $|\phi(x)|_{p}\le 1$ for all $x\in \Omega$ and
noting that, in such case,
\begin{equation} \label{bv-init}
    F^*(A^*u) \ge \sup_{\phi \in C_c^1(\Omega)^N \atop |\phi(x)|_{p}\le 1, \: \forall x\in \Omega} \left\{ \int_\Omega  \tilde{u} \: \div \phi \, \mathrm{d}x  - \gamma |\Omega|\right\}
\end{equation}
Therefore, we have $\tilde{u} \in \mathrm{BV}(\Omega)$ since $F^*(A^* u) < \infty$ the result is proven.
\end{proof}

In what follows, we show that if $F^*(A^* u) < \infty$ then $\tilde{u}$, the restriction of $u$ to $L^1(\Omega)\subset \mathrm{M}(\Omega)$, satisfies $\tilde{u} \in \mathbf{K}_q$ by first proving that $\tilde{u} \in W^{1,\infty}(\Omega)$
with the $q$-norm of the weak gradient that is bounded above by $\gamma$, and secondly, we deduce that $\tilde{u}$ vanishes at the boundary in the trace sense.

\begin{lemma} \label{lemma-gammabound}
        If $F^*(A^* u) < \infty$ for $u\in\mathrm{M}(\Omega)^*$, then the restriction of $u$ to the closed subspace $L^1(\Omega)\subset \mathrm{M}(\Omega)$ denoted by $\tilde{u}$ satisfies  $\tilde{u} \in W^{1,\infty}(\Omega)$ and $|\nabla \tilde{u}|_q\le \gamma$ a.e. in $\Omega$.
\end{lemma}
\begin{proof}
We first show that $F^*(A^*u)<\infty$ implies that $F^*(A^*u)=0$. This
follows from a scaling argument.
Note that $F^*(A^*u)$ is
the supremum of
$L(\bm{\mu})= \langle A^*u,\bm{\mu}\rangle - \gamma \|\bm{\mu}\|_{\mathrm{M}_p}$ and since $L(0)=0$, then $F^*(A^*u)\geq 0$.
Since $\mathrm{DM}(\Omega)$ is a Banach space
and $L$ is positively homogeneous, for any $a > 0$
and $\bm{\mu} \in \mathrm{DM}(\Omega)$ we
have $a \bm{\mu} \in \mathrm{DM}(\Omega)$
and $L(a \bm{\mu}) = a L(\bm{\mu})$. Hence,
if $L(\bm{\sigma}) >0$ for any $\bm{\sigma} \in \mathrm{DM}(\Omega)$ then
\begin{equation}
    \sup_{a >0}L(a \bm{\sigma}) \le  \sup_{\bm{\mu}\in \mathrm{DM}(\Omega)}L(\bm{\mu}) =F^*(A^*u)<\infty.
\end{equation}
Since the lefthand side above goes to infinity, it follows that $L(\bm{\sigma})\leq 0 $ for all $\bm{\sigma} \in \mathrm{DM}(\Omega)$.
Finally, since $L(0)=0$, the supremum is at least zero.
Hence, $F^*(A^*u) = \sup_{\bm{\mu}\in \mathrm{DM}(\Omega)}L(\bm{\mu}) =0$.

\emph{Step 1}: If $F^*(A^* u) < \infty$ then $F^*(A^* u) =0$, then by \Cref{lem:yBV} we observe that then the restriction of $u$ to the closed subspace $L^1(\Omega)$ satisfies $\tilde{u} \in L^\infty(\Omega)\cap\mathrm{BV}(\Omega)$. In particular, we have that the distributional gradient $D\tilde{u}$ of $\tilde{u}$ is an element in $\mathrm{M}(\Omega)^N$. Further, note that repeating the argument leading to \cref{bv-init} with $\phi\in C_c^1(U)^N$, $|\phi|_p\le1$ (so that $\int_\Omega|\phi|_p\dif x\le|U|$),  above and applying
the definition of the total variation semi-norm yields
\begin{equation} \label{base-ineq}
       |D\tilde{u}|_q(U) = \sup_{\phi \in C_c^1(U)^N \atop |\phi(x)|_{p} \le 1, \: \forall x\in U} \left\{ \int_U  \tilde{u}  \:\div \phi \, \mathrm{d}x \right\} \le  F^*(A^*u)  +  \gamma |U|=\gamma |U|,
\end{equation}
for any open $U\subset \subset \Omega$.

\emph{Step 2}: We now show that $\tilde{u} \in W^{1,1}(\Omega)$. Initially, we rewrite \cref{base-ineq} as
\begin{equation}\label{eq:Dylessgamma}
       |D\tilde{u} |_q(U) \le  \gamma |U| \qquad U \subset \subset \Omega.
\end{equation}
Exploiting inner and outer regularity
of $|D\tilde{u} |_q$ and the Lebesgue measure yields $|D\tilde{u} |_q(U) \le \gamma |U|$
for any Borel measurable $U$ subset of $\Omega$.

Immediately, this
implies that $|D\tilde{u} |_q$ and $D\tilde{u} $ are absolutely continuous
with respect to the Lebesgue measure.
It follows from Lebesgue decomposition theorem
for $\mathrm{BV}(\Omega)$ functions, see \cite[Chapter 5]{evans-gariepy},
that $\tilde{u} $ is weakly differentiable and that its weak gradient satisfies $\nabla \tilde{u}  \in L^1(\Omega)$ so that
\begin{equation}\label{eq:Dy=Df}
	 D\tilde{u}  = \nabla \tilde{u}  \:\mathrm{d} x,
\end{equation}
 so that $\tilde{u}  \in W^{1,1}(\Omega)$.

\emph{Step 3:} Now we show that $|\nabla \tilde{u}| _q \le \gamma$ a.e. in $\Omega$ and thus that $\tilde{u} \in W^{1,\infty}(\Omega)$. From \eqref{eq:Dy=Df} it follows directly that $|D\tilde{u} |_q=|\nabla \tilde{u} |_q$ and from \eqref{eq:Dylessgamma} we observe that
\begin{equation*}
    \frac{1}{|U|}\int_U |\nabla \tilde{u} |_q \dif x\leq \gamma,
\end{equation*}
for every open subset $U$ of $\Omega$. So by the Lebesgue Differentiation Theorem we obtain that $|\nabla \tilde{u} |_q \leq \gamma$ a.e. in $\Omega$, and then $\nabla \tilde{u} \in L^\infty(\Omega)^N$. Further, since $\Omega$ is bounded and Lipschitz, an application of the Sobolev embedding theorem (see \cite{adams_fournier_2003}) implies
\begin{equation*}
    |\tilde{u} (x_1)-\tilde{u} (x_2)|\leq C_\Omega \gamma\, |x_1-x_2|
\end{equation*}
for all $x_1,x_2\in \Omega$ which implies that not only $\tilde{u} \in L^\infty(\Omega)$, but that $\tilde{u} $ is also Lipschitz.
\end{proof}

\begin{lemma} \label{final-fench}
    If $F^*(A^* u) < \infty$ for $u\in\mathrm{M}(\Omega)^*$, then $\tilde{u}$, the restriction  of $u$ to the closed subspace $L^1(\Omega)\subset \mathrm{M}(\Omega)$,  satisfies $\tilde{u}\vert_{\partial \Omega} = 0$ in the sense of the Sobolev trace and hence $\tilde{u} \in W_0^{1,\infty}(\Omega)$.
\end{lemma}

\begin{proof}
   Since we assume that $F^*(A^*u) < \infty$ , by the previous proof $F^*(A^*u) =0$. Further, from the previous lemma, $\tilde{u}$ is Lipschitz, so we observe
\begin{align}
	 0 = F^*(A^* u) &= \sup_{\bm{\mu} \in \mathrm{DM}(\Omega)}\left\{ \langle  A^* u , \bm{\mu} \rangle_{  \mathrm{DM}(\Omega)^* , \mathrm{DM}(\Omega) }
	 - \gamma \| \bm{\mu} \|_{\mathrm{M}_p} \right\} \\
	 &\ge \sup_{\phi \in C^1(\overline{\Omega})^N  } \left\{ \langle A^*  u ,  \phi \, \mathrm{d}x  \rangle_{ \mathrm{DM}(\Omega)^* , \mathrm{DM}(\Omega) }
	 - \gamma \int_\Omega |\phi|_p\dif x   \right\}\\
	 &= \sup_{\phi \in C^1(\overline{\Omega})^N  } \left\{ \int_{\Omega}  \tilde{u} \: \div \phi \, \mathrm{d}x
	 - \gamma \int_\Omega |\phi|_p\dif x  \right\}\\
	 &= \sup_{\phi \in C^1(\overline{\Omega})^N  } \left\{  \int_{\partial \Omega} \tilde{u}\,   \phi \cdot \nu \, \mathrm{d} \mathcal{H}^{N-1}  - \int_{\Omega}  \nabla \tilde{u} \cdot \phi \, \mathrm{d}x
	 - \gamma \int_\Omega |\phi|_p\dif x \right\} .
\end{align}
where $\nu$ is the outer unit normal vector at the boundary $\partial\Omega$.

Then, by \Cref{lemma-gammabound}, $|\nabla \tilde{u}|_q\le \gamma$ a.e. in $\Omega$, so that for any $\phi \in C^1(\overline{\Omega})^N$ we observe that
\begin{equation*}
	\int_{\partial \Omega} \tilde{u}\,   \phi \cdot \nu \, \mathrm{d} \mathcal{H}^{N-1}  \le   2\gamma \int_\Omega |\phi|_p\dif x.
\end{equation*}
Without loss of generality, we may assume that $\int_{\partial \Omega} \tilde{u}\,   \phi \cdot \nu \, \mathrm{d} \mathcal{H}^{N-1} \ge 0$ otherwise we can choose $-\phi$. Thus,
\begin{equation*}
	\left|\int_{\partial \Omega} \tilde{u}\,   \phi \cdot \nu \, \mathrm{d} \mathcal{H}^{N-1} \right| \le   2\gamma \int_\Omega |\phi|_p\dif x.
\end{equation*}
Let $\varphi \in C^1(\overline{\Omega})^N$ be arbitrary. Define $\Omega_\epsilon=\{x\in \Omega: \mathrm{dist}(x,\partial\Omega)\geq \epsilon\}$. By Urysohn's lemma (and mollification), there is some
$\chi_\ep \in C^{\infty}(\overline{\Omega})$
such that $0 \le \chi_\ep \le 1$, $\chi_\ep = 0$
on $\Omega_\epsilon$, and $\chi_\ep = 1$ on $\partial \Omega$. Selecting $\phi_\epsilon=\varphi\chi_\epsilon$ in the above inequality (note $\phi_\epsilon=\varphi$ on $\partial\Omega$) leads to
\begin{equation*}
	\left|\int_{\partial \Omega} \tilde{u}\,   \varphi \cdot \nu \, \mathrm{d} \mathcal{H}^{N-1} \right| \le   2\gamma \int_{\Omega\setminus\Omega_\epsilon} |\phi_\epsilon|_p\dif x\leq 2\gamma \|\varphi\|_{L_p^\infty(\Omega)^N} |\Omega\setminus\Omega_\epsilon|.
\end{equation*}

Since the right hand side goes to zero as $\epsilon\downarrow 0$ and $\varphi \in C^1(\overline{\Omega})^N$ is arbitrary, then the fact that  $u$ is zero (in the trace sense) on
$\partial \Omega$ follows from a classical density argument on the boundary. Hence, combining this observation with \lemref{lemma-gammabound}, we conclude that $F^*(A^* u) =0$ implies
$\tilde{u} \in W_0^{1,\infty}(\Omega)$.
\end{proof}

The previous three lemmas consider only the restriction $\tilde{u}$ of $u\in \mathrm{M}(\Omega)^*$ to $L^1(\Omega)\subset \mathrm{M}(\Omega)$. In fact, it is shown by \Cref{lem:yBV}, \Cref{lemma-gammabound}, and \Cref{final-fench}  that $F^*(A^* u) < \infty$ imply that $\tilde{u}\in \mathbf{K}_q$.  The following result determines that $u$ is actually its restriction $\tilde{u}$.

\begin{theorem} \label{lem:y-integral}
    Let $u \in \mathrm{M}(\Omega)^*$ satisfy $F^*(A^* u) < \infty$, and let
    $\tilde{u}$ denote the Lipschitz representative of the restriction of $u$ to
    $L^1(\Omega)$ obtained in \Cref{lem:yBV}, \Cref{lemma-gammabound} and \Cref{final-fench}, that is,
    $\tilde{u} \in W_0^{1,\infty}(\Omega)$, $|\nabla \tilde{u}|_q \le \gamma$ a.e.\ in $\Omega$, and
    \begin{equation} \label{eq:yL1}
        \langle u , \phi \dif x \rangle_{\mathrm{M}(\Omega)^*, \mathrm{M}(\Omega)}
        = \int_{\Omega} \tilde{u} \, \phi \dif x,
    \end{equation}
    for all $\phi \in L^1(\Omega)$. Then
    \begin{equation} \label{eq:yM}
        \langle u , \mu \rangle_{\mathrm{M}(\Omega)^*, \mathrm{M}(\Omega)}
        = \int_{\Omega} \tilde{u} \, \mathrm{d}\mu,
    \end{equation}
    for all $\mu \in \mathrm{M}(\Omega)$, that is $u$ is uniquely determined by $\tilde{u}$.
\end{theorem}

\begin{proof}
We separate the proof in steps for the sake of clarity.

    \emph{Step 1: The construction of a condition implied by $F^*(A^*u) < \infty$.}
    By the first paragraph of the proof of \Cref{lemma-gammabound}, it follows that  $F^*(A^* u) < \infty$ implies $F^*(A^* u) = 0$. Since
    $\langle A^* u , \bm{\mu} \rangle = \langle u , \div \bm{\mu} \rangle_{\mathrm{M}(\Omega)^*, \mathrm{M}(\Omega)}$, then
     \begin{equation*}
        0=F^*(A^*u) = \sup_{\bm{\mu} \in \mathrm{DM}(\Omega)} (\langle u , \div \bm{\mu} \rangle_{\mathrm{M}(\Omega)^*, \mathrm{M}(\Omega)} - \gamma \|\bm{\mu}\|_{\mathrm{M}_p} ).
    \end{equation*}
Hence,  $\langle u , \div \bm{\mu} \rangle_{\mathrm{M}(\Omega)^*, \mathrm{M}(\Omega)} \le \gamma \|\bm{\mu}\|_{\mathrm{M}_p}$
    for all $\bm{\mu} \in \mathrm{DM}(\Omega)$, and replacing $\bm{\mu}$ by $-\bm{\mu}$ yields
    \begin{equation} \label{eq:divbound}
         | \langle u , \div \bm{\mu} \rangle_{\mathrm{M}(\Omega)^*, \mathrm{M}(\Omega)}|
        \le \gamma \|\bm{\mu}\|_{\mathrm{M}_p}
        \qquad \forall \bm{\mu} \in \mathrm{DM}(\Omega).
    \end{equation}

    \emph{Step 2: Truncation, mollification and splitting of terms.}
    Fix $\mu \in \mathrm{M}(\Omega)$ and $\delta > 0$, and consider the following restriction to $\mu$ to a compactly supported set $\Omega_\delta$
    \begin{equation*}
        \mu_\delta := \mu \Lcorner \Omega_\delta,
        \quad \text{ where } \quad
        \Omega_\delta := \{ x \in \Omega : \mathrm{dist}(x, \partial\Omega) \ge \delta \},
        \qquad
    \end{equation*}
    that is $\mu_\delta$ is the restriction of $\mu$ to the compact set $\Omega_\delta$.  Set $ \epsilon := \delta / 2 $ and define
    \begin{equation*}
        (\rho_\epsilon \ast \mu_\delta)(z) := \int_{\Omega} \rho_\epsilon(z - x) \dif\mu_\delta( x).
    \end{equation*}
    For $x \in \Omega_\delta$ we have $B(x,\delta) \subset \Omega$, so
    $\rho_\epsilon \ast \mu_\delta \in C_c^\infty(\Omega)$. We split
    \begin{equation*}
        \langle u , \mu \rangle_{\mathrm{M}(\Omega)^*, \mathrm{M}(\Omega)}
        - \int_{\Omega} \tilde{u} \, \mathrm{d}\mu
        = \mathrm{I} + \mathrm{II} + \mathrm{III},
    \end{equation*}
    where
    \begin{align*}
        \mathrm{I} &:= \langle u , \mu - \mu_\delta \rangle_{\mathrm{M}(\Omega)^*, \mathrm{M}(\Omega)}
            - \int_{\Omega} \tilde{u} \, \mathrm{d}(\mu - \mu_\delta), \\
        \mathrm{II} &:= \langle u , \mu_\delta \rangle_{\mathrm{M}(\Omega)^*, \mathrm{M}(\Omega)}
            - \langle u , (\rho_\epsilon \ast \mu_\delta) \dif x \rangle_{\mathrm{M}(\Omega)^*, \mathrm{M}(\Omega)}, \\
        \mathrm{III} &:= \langle u , (\rho_\epsilon \ast \mu_\delta) \dif x \rangle_{\mathrm{M}(\Omega)^*, \mathrm{M}(\Omega)}
            - \int_{\Omega} \tilde{u} \, \mathrm{d}\mu_\delta .
    \end{align*}

    \emph{Step 3: Estimate of $\mathrm{I}$.}
    Since $u \in \mathrm{M}(\Omega)^*$ and $\tilde{u}$ is Lipschitz and bounded,    \begin{equation*}
        |\mathrm{I}| \le \left( \|u\|_{\mathrm{M}(\Omega)^*} + \|\tilde{u}\|_{L^\infty(\Omega)} \right)
        |\mu|(\Omega \setminus \Omega_\delta),
    \end{equation*}
    where we have used $|\mu-\mu_\delta|(\Omega)=|\mu|(\Omega \setminus \Omega_\delta)$.

    \emph{Step 4: Estimate of $\mathrm{II}$.}
    For arbitrary $\phi \in C_0(\Omega)^N$, we define $\bm{\sigma}_\delta$
    \begin{equation} \label{eq:muDelta}
        \langle \bm{\sigma}_\delta , \phi \rangle
        := \int_{\Omega} \int_{\mathbb{R}^N} \int_0^1 \rho_\epsilon(h) \,
           \phi(x + th) \cdot h \dif t \dif h \, \dif\mu_\delta( x).
    \end{equation}
    The integrand is continuous and bounded in $(x,h,t)$ on a compact set; note that $\rho_\epsilon(h)=\epsilon^{-N}\rho(h/\epsilon)$ and $\operatorname{supp}\rho\subset\{|x|_2\le1\}$, so we have $\rho_\epsilon(h)\neq0 $ implies $|h/\epsilon|_2\le1$, that is $|h|_2\le\epsilon $. Moreover, for  $x \in \Omega_\delta$, we have $x+th\in B(x,\delta)\subset\Omega$. Additionally, by H\"older's inequality
    \begin{equation*}
    	|\phi(x+th) \cdot h| \le |\phi(x+th)|_q \, |h|_p \le c_p \, \epsilon \, |\phi(x+th)|_q,
    \end{equation*}
    whenever $\rho_\epsilon(h) \neq 0$, where
        \begin{equation*}
        c_p := \max \{ |h|_p : h \in \mathbb{R}^N, \ |h|_2 \le 1 \},
        \qquad \text{so that} \qquad |h|_p \le c_p |h|_2 \quad \forall h \in \mathbb{R}^N .
    \end{equation*}
   Hence \eqref{eq:muDelta} defines a bounded linear functional on
    $C_0(\Omega)^N$, and by the Riesz representation theorem $\bm{\sigma}_\delta \in \mathrm{M}(\Omega)^N$.
    Using \cref{eq:TVmu} together with $\int \rho_\epsilon = 1$, we obtain
    \begin{equation*}
        \|\bm{\sigma}_\delta\|_{\mathrm{M}_p}
        \le c_p \, \epsilon \, |\mu|(\Omega_\delta)
        \le c_p \, \epsilon \, \|\mu\|_{\mathrm{M}} .
    \end{equation*}
    Let $\varphi \in C_c^\infty(\Omega)$. By the fundamental theorem of calculus,
    $\int_0^1 \nabla\varphi(x + th) \cdot h \dif t = \varphi(x+h) - \varphi(x)$. The use of Fubini's Theorem,
    the substitution $z = x + h$ and $\int \rho_\epsilon = 1$ then give
    \begin{equation*}
        \int_{\Omega} \nabla \varphi \cdot \mathrm{d}\bm{\sigma}_\delta
        = \int_{\Omega} \int_{\mathbb{R}^N} \rho_\epsilon(h) \big( \varphi(x+h) - \varphi(x) \big) \dif h \, \mu_\delta(\dif x)
        = \int_{\Omega} \varphi \, (\rho_\epsilon \ast \mu_\delta) \dif z - \int_{\Omega} \varphi \, \mathrm{d}\mu_\delta .
    \end{equation*}
    Comparing with \cref{eq:divm}, we conclude that $\bm{\sigma}_\delta \in \mathrm{DM}(\Omega)$ with
    \begin{equation} \label{eq:divmuDelta}
        \div \bm{\sigma}_\delta = \mu_\delta - (\rho_\epsilon \ast \mu_\delta) \dif x \in \mathrm{M}(\Omega).
    \end{equation}
    Therefore, by \eqref{eq:divbound},
    \begin{equation*}
        |\mathrm{II}|
        = \left| \langle u , \div \bm{\sigma}_\delta \rangle_{\mathrm{M}(\Omega)^*, \mathrm{M}(\Omega)} \right|
        \le \gamma \|\bm{\sigma}_\delta\|_{\mathrm{M}_p}
        \le \gamma \, c_p \, \epsilon \, \|\mu\|_{\mathrm{M}} .
    \end{equation*}

    \emph{Step 5: Estimate of $\mathrm{III}$.}
    We first show that for $x \in \Omega_\delta$ and $|h|_2 \le \epsilon$,
    \begin{equation} \label{eq:lipball}
        |\tilde{u}(x + h) - \tilde{u}(x)| \le \gamma |h|_p \le \gamma \, c_p \, \epsilon .
    \end{equation}
    Indeed, the segment $[x, x+h]$ lies in the ball $B(x,\delta) \subset \Omega$. For
    $0 < \eta < \delta/2$, the function $\rho_\eta \ast \tilde{u}$ is smooth on
    $\overline{B(x, \delta/2)}$ and, by Jensen's inequality, $|\nabla(\rho_\eta \ast \tilde{u})|_q \le \gamma$ due to $|\nabla\tilde{u}|_q \le \gamma$ a.e. in $\Omega$ by \Cref{lemma-gammabound}.
    Integrating along the segment $[x, x+h]$ yields that
    \begin{equation*}
    	(\rho_\eta \ast \tilde{u})(x+h) - (\rho_\eta \ast \tilde{u})(x)=\int_0^1 \frac{\dif }{\dif t} (\rho_\eta \ast \tilde{u})(x+th) \dif t = \int_0^1\nabla(\rho_\eta \ast \tilde{u})(x+th) \cdot h\dif t.
    \end{equation*}
	Using $|\nabla(\rho_\eta \ast \tilde{u}) \cdot h| \le |\nabla(\rho_\eta \ast \tilde{u})|_q |h|_p$ implies that
	\begin{equation*}
		|(\rho_\eta \ast \tilde{u})(x+h) - (\rho_\eta \ast \tilde{u})(x)| \le \gamma |h|_p,
	\end{equation*}
    and letting $\eta \to 0$ and using the continuity of $\tilde{u}$ yields \eqref{eq:lipball}.

    Since $\rho_\epsilon \ast \mu_\delta \in L^1(\Omega)$, we may use \eqref{eq:yL1},
    Fubini's theorem and $\int \rho_\epsilon = 1$ to write
    \begin{equation} \label{eq:splitIII}
        \mathrm{III}
        = \int_{\Omega} \tilde{u} \, (\rho_\epsilon \ast \mu_\delta) \dif z - \int_{\Omega} \tilde{u} \, \mathrm{d}\mu_\delta
        = \int_{\Omega} \int_{\mathbb{R}^N} \rho_\epsilon(h) \big( \tilde{u}(x+h) - \tilde{u}(x) \big) \dif h \, \dif\mu_\delta( x).
    \end{equation}
    That is, by \eqref{eq:lipball}, we observe that
    \begin{equation*}
    	|\mathrm{III}| \le \gamma \, c_p \, \epsilon \, \|\mu\|_{\mathrm{M}}.
    \end{equation*}

    \emph{Step 6.}
    Combining Steps 3--5 and recalling that $\epsilon = \delta/2$ gives
    \begin{equation} \label{eq:finalbound}
        \left| \langle u , \mu \rangle_{\mathrm{M}(\Omega)^*, \mathrm{M}(\Omega)}
        - \int_{\Omega} \tilde{u} \, \mathrm{d}\mu \right|
        \le \left( \|u\|_{\mathrm{M}(\Omega)^*} + \|\tilde{u}\|_{L^\infty(\Omega)} \right)
            |\mu|(\Omega \setminus \Omega_\delta)
          + \gamma \, c_p \, \delta \, \|\mu\|_{\mathrm{M}} .
    \end{equation}
    We have that  $|\mu|(\Omega \setminus \Omega_\delta) \to 0$ as $\delta \downarrow 0$ due to countable additivity, then letting $\delta \downarrow 0$ in
    \eqref{eq:finalbound} proves \eqref{eq:yM}.
\end{proof}

\begin{remark}
	The key construction in the proof above is the definition in \eqref{eq:muDelta} of $\bm{\sigma}_\delta$ leading to the property \eqref{eq:divmuDelta} , that is, with
	\begin{equation*}
		 \div \bm{\sigma}_\delta = \mu_\delta - (\rho_\epsilon \ast \mu_\delta)\dif x.
	\end{equation*}
	This construction is the standard way to show that a measure and its mollification are $O(\epsilon)$ apart in the flat (Kantorovich-Rubinstein) norm; this is explored extensively on \Cref{sec:stability}. The definition of $\bm{\sigma}_\delta$ defines a Beckmann transport plan in which each point $x$ sends mass to $x+h$, with $h$ distributed according to $\rho_\epsilon$. In optimal transport, the Beckmann formulation characterizes the Wasserstein-1 distance as $W_1(\alpha,\beta)=\min\{\|\bm{\mu}\|:\operatorname{div}\bm{\mu}=\alpha-\beta\}$, with the appropriate sign convention (for transport inside a closed region; in the present setting, where mass may leave or enter through $\partial\Omega$, the corresponding quantity is the flat norm of \Cref{def:flat}, cf.\ \Cref{lem:flat}(ii)). Our $\bm{\sigma}_\delta$ is one admissible competitor for the pair $\mu_\delta$, $(\rho_\epsilon\ast\mu_\delta)\dif x$, whose cost is at most $c_p\,\epsilon\,\|\mu\|_{\mathrm{M}}$. A standard reference \cite[Chapter 4]{santambrogio2015optimal}. In the language of currents it is a homotopy formula for a translation, as in \cite{federer1969geometric}.
\end{remark}

\begin{remark}
 Even if the restriction $\tilde u$ of $u$ to $L^1(\Omega)$ belongs to $\mathbf{K}_q$ (so it is Lipschitz with $|\nabla\tilde u|_q\le\gamma$), the conclusion of the above theorem fails without the bound \eqref{eq:divbound}, as we show next. For $x_0 \in \Omega$, the functional
    \begin{equation*}
        L(\mu) := \int_{\Omega} \tilde{u} \, \mathrm{d}\mu + \mu(\{x_0\}),
        \qquad \text{ for all } \mu \in \mathrm{M}(\Omega),
    \end{equation*}
    belongs to $\mathrm{M}(\Omega)^*$ and coincides with $\tilde{u}$ on $L^1(\Omega)$, but
    $L(\delta_{x_0}) = \tilde{u}(x_0) + 1$. By \Cref{lem:y-integral}, this functional violates \eqref{eq:divbound}. Indeed, let
    $d := \mathrm{dist}(x_0, \partial\Omega)$ and choose $h \in \mathbb{R}^N$ with
    $0 < |h|_2 < d$ and $|h|_p < 1/(2\gamma)$. The measure $\bm{\mu}_h \in \mathrm{M}(\Omega)^N$
    given by
    \begin{equation*}
    	\int_\Omega \phi \cdot \mathrm{d}\bm{\mu}_h := \int_0^1 \phi(x_0 + th) \cdot h \dif t
    \end{equation*}
    satisfies $\|\bm{\mu}_h\|_{\mathrm{M}_p} \le |h|_p$ and, by \cref{eq:divm},
    $\div \bm{\mu}_h = \delta_{x_0} - \delta_{x_0 + h}$. Since $|\nabla \tilde{u}|_q \le \gamma$
    on $B(x_0, d) \supset [x_0, x_0 + h]$, we have
    $|\tilde{u}(x_0) - \tilde{u}(x_0 + h)| \le \gamma |h|_p$, and hence
    \begin{equation*}
        |L(\div \bm{\mu}_h)| = |\tilde{u}(x_0) - \tilde{u}(x_0 + h) + 1|
        \ge 1 - \gamma |h|_p > \tfrac{1}{2} > \gamma \|\bm{\mu}_h\|_{\mathrm{M}_p},
    \end{equation*}
    and, in fact,
\begin{equation*}
	\frac{|L(\operatorname{div}\bm{\mu}_h)|}{\|\bm{\mu}_h\|_{\mathrm M_p}}\ge\frac{1-\gamma|h|_p}{|h|_p}\xrightarrow[h\to0]{}\infty.
\end{equation*}
\end{remark}

The previous result admits a beautiful representation of a particular subspace of $\mathrm{M}(\Omega)^*$ (outside of the convex analysis description above) and of interest in its own right;  we state the result as the next corollary.

\begin{corollary}
	  Let $u \in \mathrm{M}(\Omega)^*$  and suppose that
    $\tilde{u}$, the representative of the restriction of $u$ to
    $L^1(\Omega)$, satisfies $\tilde{u} \in W_0^{1,\infty}(\Omega)$. Then, if for some $C>0$
    \begin{equation*}
    	  | \langle u , \div \bm{\mu} \rangle_{\mathrm{M}(\Omega)^*, \mathrm{M}(\Omega)}|
        \le C \|\bm{\mu}\|_{\mathrm{M}_p},
    \end{equation*}
    for all $\bm{\mu} \in \mathrm{DM}(\Omega)$ we have that $u=\tilde{u}$, i.e., $\langle u,\mu\rangle_{\mathrm{M}(\Omega)^*,\mathrm{M}(\Omega)}=\int_\Omega\tilde u\dif\mu$ for all $\mu\in\mathrm{M}(\Omega)$.
\end{corollary}

\begin{remark} \label{rem:G*valid}
    By \Cref{lem:y-integral}, every $u \in \mathrm{M}(\Omega)^*$ with $F^*(A^* u) < \infty$
    acts on $\mathrm{M}(\Omega)$ by integration against its Lipschitz representative
    $\tilde{u} \in \mathbf{K}_q$. Since only such $u$ contribute to the supremum in \cref{fench-main},
    formula \eqref{eq:G*internal} may be applied to $-u$ for every relevant $u$ without further
    assumptions, and the supremum may be taken over $\mathbf{K}_q$.
\end{remark}

The combination of the above lemmas leads to the following result.

\begin{theorem}\label{thm:StrongDual}
    The Fenchel Dual of Problem \eqref{meas:prob4} is Problem \eqref{eq:Pprime} and strong duality holds, that is, there is no duality gap:
    \begin{equation*}
    	\inf_{\bm{\mu}\in\mathrm{DM}(\Omega)}\mathcal{K}(\bm{\mu})=-\inf_{u\in \mathbf{K}_q}\mathcal{P}(u).
    \end{equation*}
\end{theorem}

\begin{proof}
As stated at the beginning of this section, weak duality holds elementarily as stated in \eqref{fench-main}.
 \begin{equation}
    \inf_{ \bm{\mu} \in \mathrm{DM}(\Omega) } F(\bm{\mu}) + G(A \bm{\mu} )
    \geq  \sup_{ u \in \mathrm{M}(\Omega)^* } -F^{*}(A^* u) - G^*(-u).
 \end{equation}
 Strong duality, that is equality in the expression above holds if and only if
 \begin{equation*}
    h(\theta):= \inf_{ \bm{\mu} \in  \mathrm{DM}(\Omega) } F(\bm{\mu}) + G(A \bm{\mu} +\theta)
 \end{equation*}
 is lower semicontinuous at $\theta=0$. In our setting, $h:\mathrm{M}(\Omega)\to \mathbb{R}$
 \begin{equation*}
     h(\theta)=\inf_{ \bm{\mu} \in \mathrm{DM}(\Omega) }\left(\frac{1}{2} \int_{\Omega} \left| \mathrm{div}\, \bm{\mu} +\theta- \lambda \right|^2 \, \mathrm{d}x  + \gamma \| \bm{\mu} \|_{\mathrm{M}_p}\right),
 \end{equation*}
 where we assume that the right hand side equals $+\infty$ if $\mathrm{div}\, \bm{\mu} +\theta- \lambda\notin L^2(\Omega)$. Note that by the surjectivity of the divergence operator in \Cref{prop:divsurj}, there exist measures $\bm{\Lambda}$ and $\bm{\Theta}$ such that $\div \bm{\Lambda}=\lambda$ and $\div \bm{\Theta}=\theta$ so that the right hand side is dominated by $\gamma\|\bm{\Lambda}-\bm{\Theta}\|_{\mathrm{M}_p}$. In particular, the existence result in \Cref{meas-exists} is directly applicable that for any sequence $\{\theta_n\}$ converging to zero in $\mathrm{M}(\Omega)$, there exist a sequence of minimizers $\{\bm{\mu}_n\}$ so that
  \begin{equation*}
     h(\theta_n)= \left(\frac{1}{2} \int_{\Omega} \left| \mathrm{div}\, \bm{\mu}_n +\theta_n- \lambda \right|^2 \, \mathrm{d}x  + \gamma \| \bm{\mu}_n \|_{\mathrm{M}_p}\right).
 \end{equation*}
 Passing first to a subsequence (not relabelled) along which $\{h(\theta_n)\}$ has the limit $\liminf_{n\to \infty}h(\theta_n)$ (the values $h(\theta_n)\le\gamma(\|\bm{\Lambda}\|_{\mathrm{M}_p}+D\|\theta_n\|_{\mathrm{M}})$ are bounded, so $\{\bm{\mu}_n\}$ and $\{\div\bm{\mu}_n+\theta_n-\lambda\}$ are bounded in $\mathrm{M}(\Omega)^N$ and $L^2(\Omega)$). Then to a further subsequence, analogously as done in the proof of \Cref{meas-exists}, it follows that
\begin{equation*}
    \bm{\mu}_n \rightharpoonup \bm{\mu}^* \qquad \text{ and } \qquad   (\div \, \bm{\mu}_n +\theta_n - \lambda)\rightharpoonup (\div \, \bm{\mu}^* - \lambda)
\end{equation*}
in $\mathrm{M}(\Omega)^N$ and $L^2(\Omega)$, respectively. Hence,
  \begin{equation}\label{eq:liminfdual}
      \left(\frac{1}{2} \int_{\Omega} \left| \mathrm{div}\, \bm{\mu}^* - \lambda \right|^2 \, \mathrm{d}x  + \gamma \| \bm{\mu}^* \|_{\mathrm{M}_p}\right)\leq \liminf_{n\to\infty} h(\theta_n).
 \end{equation}
Further, by \Cref{prop:divsurj}, there exist  $\{\bm{\Theta}_n\}$ such that $\div \bm{\Theta}_n=\theta_n$
and further $\|\bm{\Theta}_n\|_{\mathrm{M}_p}\leq D\|\theta_n\|_{\mathrm{M}}$ so that $\bm{\Theta}_n\to 0$ as $n\to\infty$ in $\mathrm{M}(\Omega)^N$ given that $\theta_n\to 0$ as $n\to\infty$ in $\mathrm{M}(\Omega)$. Hence, for arbitrary $\bm{\mu}\in \mathrm{DM}(\Omega)$ such that $\div \bm{\mu} -\lambda \in L^2(\Omega)$ we have
\begin{align*}
     h(\theta_n)&\leq  \left(\frac{1}{2} \int_{\Omega} \left| \mathrm{div}\,( \bm{\mu}-\bm{\Theta}_n ) +\theta_n- \lambda \right|^2 \, \mathrm{d}x  + \gamma \| \bm{\mu}-\bm{\Theta}_n \|_{\mathrm{M}_p}\right)\\
     &=  \left(\frac{1}{2} \int_{\Omega} \left| \mathrm{div}\, \bm{\mu}- \lambda \right|^2 \, \mathrm{d}x  + \gamma \| \bm{\mu}-\bm{\Theta}_n \|_{\mathrm{M}_p}\right),
 \end{align*}
 so that
 \begin{equation*}
     \limsup_{n\to\infty}h(\theta_n)\leq  \left(\frac{1}{2} \int_{\Omega} \left| \mathrm{div}\, \bm{\mu}- \lambda \right|^2 \, \mathrm{d}x  + \gamma \| \bm{\mu} \|_{\mathrm{M}_p}\right).
 \end{equation*}
 In particular, based on \eqref{eq:liminfdual} this implies that
  \begin{equation}
      \left(\frac{1}{2} \int_{\Omega} \left| \mathrm{div}\, \bm{\mu}^* - \lambda \right|^2 \, \mathrm{d}x  + \gamma \| \bm{\mu}^* \|_{\mathrm{M}_p}\right)\leq \left(\frac{1}{2} \int_{\Omega} \left| \mathrm{div}\, \bm{\mu}- \lambda \right|^2 \, \mathrm{d}x  + \gamma \| \bm{\mu} \|_{\mathrm{M}_p}\right)
 \end{equation}
 since the above holds for for arbitrary $\bm{\mu}\in \mathrm{DM}(\Omega)$ such that $\div \bm{\mu} -\lambda \in L^2(\Omega)$, $\bm{\mu}^*$ is a minimizer, i.e.,
 \begin{equation*}
    h(0)= \left(\frac{1}{2} \int_{\Omega} \left| \mathrm{div}\, \bm{\mu}^* - \lambda \right|^2 \, \mathrm{d}x  + \gamma \| \bm{\mu}^* \|_{\mathrm{M}_p}\right).
 \end{equation*}
 That is, $h$ is lower-semicontinuous at zero, and strong duality is proven.
\end{proof}

Strong duality, together with the solvability of both problems, yields the
\textit{extremality relations} of Fenchel--Rockafellar duality. For a convex functional
$\Phi : X \to \mathbb{R}\cup\{+\infty\}$ on a Banach space $X$ and $\hat{x}\in X$ with
$\Phi(\hat{x})<\infty$, we denote by
\begin{equation} \label{eq:subdiffdef}
    \partial \Phi(\hat{x}) := \left\{ x^* \in X^* : \langle x^*, x - \hat{x} \rangle_{X^*,X} \le \Phi(x) - \Phi(\hat{x}) \quad \forall x \in X \right\}
\end{equation}
the \textit{subdifferential} of $\Phi$ at $\hat{x}$. In the abstract setting of
\Cref{fench-def}, the following holds; see \cite[Proposition III.4.1]{ekeland_temam} and,
for the general perturbational version, \cite[Proposition III.2.4]{ekeland_temam}: if
$\bm{\mu}^* \in \mathrm{DM}(\Omega)$ solves the primal problem, $u^* \in \mathbf{K}_q$ solves the dual problem, and
$\inf_{\bm{\mu}}\{F(\bm{\mu}) + G(A \bm{\mu})\} = \sup_{u}\{-F^*(A^*u) - G^*(-u)\}$ is finite, then
\begin{equation} \label{eq:extremalabs}
    A^* u^* \in \partial F(\bm{\mu}^*)
    \qquad \text{and} \qquad
    -u^* \in \partial G(A \bm{\mu}^*);
\end{equation}
conversely, any pair $(\bm{\mu},u)$ satisfying \eqref{eq:extremalabs} consists of
solutions of the primal and dual problems, and there is no duality gap. In our setting,
\Cref{thm:StrongDual} provides the absence of a duality gap, so \eqref{eq:extremalabs}
holds at every pair of solutions. The next result makes the two relations explicit.

\begin{corollary}[\textsc{Extremality Relation}]\label{cor:extremal}
Let $\bm{\mu}^*\in \mathrm{DM}(\Omega)$ be a solution of \eqref{meas:prob4} (see \Cref{meas-exists}) and let $ u^*\in \mathbf{K}_q$ be the unique solution to \eqref{eq:Pprime} (see \Cref{meas-exists*}). Then, the pair $(\bm{\mu}^*,u^*)$ satisfy the extremality relations:
\begin{itemize}
	\item[$\mathrm{(i)}$]  $-u^* \in \partial G(A\bm{\mu}^*)$, which is equivalent to
	\begin{equation}\label{eq:extremal1}
	 u^*=\lambda-\div\:\bm{\mu}^*\qquad\text{in }L^2(\Omega);
\end{equation}
in particular $\lambda-\div\,\hat{\bm{\mu}}\in \mathbf{K}_q$ is the same for all solutions $\hat{\bm{\mu}}$ of \eqref{meas:prob4}.
\item[$\mathrm{(ii)}$] $A^* u^* \in \partial F(\bm{\mu}^*) = \gamma\, \partial \|\cdot\|_{\mathrm{M}_p}(\bm{\mu}^*)$, that is,
        \begin{equation} \label{eq:extremal2}
            \int_\Omega u^* \dif\, (\div \bm{\mu}) - \int_\Omega u^* \dif \,(\div \bm{\mu}^*)
            \le \gamma \|\bm{\mu}\|_{\mathrm{M}_p} - \gamma \|\bm{\mu}^*\|_{\mathrm{M}_p}
            \qquad \forall \bm{\mu} \in \mathrm{DM}(\Omega),
        \end{equation}
        which, given that $u^* \in \mathbf{K}_q$, is equivalent to
        \begin{equation} \label{eq:extremal2b}
            \int_\Omega u^* \dif \,(\div \bm{\mu}^*) = \gamma \|\bm{\mu}^*\|_{\mathrm{M}_p}.
        \end{equation}
\end{itemize}
Conversely, if $\bm{\mu} \in \mathrm{DM}(\Omega)$ and $u \in \mathbf{K}_q$ satisfy
    \eqref{eq:extremal1} and \eqref{eq:extremal2b} (with $\bm{\mu}, u$ in place of $\bm{\mu}^*, u^*$),
    then $\bm{\mu}$ solves \eqref{meas:prob4} and $u$ solves \eqref{eq:Pprime}.
\end{corollary}

\begin{remark}
	 Since $\langle A^*u^*, \phi \dif x \rangle = \int_\Omega u^* \div \phi \dif x = -\int_\Omega \nabla u^* \cdot \phi \dif x$
    for all $\phi \in C_c^1(\Omega)^N$, the functional $A^*u^*$ acts as $-\nabla u^*$ on smooth
    vector fields, and $\mathrm{(ii)}$ is the rigorous form of the relation
    \begin{equation*}
        -\nabla u^* \in \gamma\, \partial \|\cdot\|_{\mathrm{M}_p}(\bm{\mu}^*).
    \end{equation*}
\end{remark}

In the next section we make use of these extremality relations in the context of perturbation analysis.

\section{Stability with Respect to  Perturbations of \texorpdfstring{$\lambda$}{lambda}}\label{sec:stability}

Throughout this section we make the dependence on the data explicit and write $\mathcal{K}(\bm{\mu};\lambda)$ and $\mathcal{P}(u;\lambda)$ for the functionals of Problems \eqref{meas:prob4} and \eqref{eq:Pprime}, respectively. For $\lambda\in\mathrm{M}(\Omega)$ we denote by $\mathcal{S}(\lambda)\subset \mathrm{DM}(\Omega)$ the set of solutions of \eqref{meas:prob4}, which is nonempty by \Cref{meas-exists}, and we recall that \eqref{eq:Pprime} has a unique solution in
\begin{equation*}
	\mathbf{K}_q = \{ u \in W_0^{1,\infty}(\Omega) : |\nabla u|_q \le \gamma \,\, \text{a.e. in }\Omega\}
\end{equation*}
by \Cref{meas-exists*}.
The question we address is the following: if $\lambda$ is replaced by a sequence $\{\lambda_n\}$ in $\mathrm{M}(\Omega)$ with $\lambda_n\rightharpoonup\lambda^*$ in the sense of \Cref{def:Weak}, do the solutions of \eqref{meas:prob4} and \eqref{eq:Pprime} with data $\lambda_n$ converge to solutions of the same problems with data $\lambda^*$? The key observation is that (for bounded sequences, which is automatic for weakly convergent ones) weak convergence of the data is equivalent to convergence in a flat (Kantorovich--Rubinstein--Beckmann) norm, which can be posed as the norm that controls both problems. In fact, the use of the flat norm allows us to determine exact rates of convergence based on the data of the problems.

\subsection{The Flat Norm}

 While the perturbation analysis could be done by only considering the weak topology in the space of Borel measures, this would prevent us from understanding rates of convergences. The introduction of the flat norm provides significant amount of more information in the perturbation analysis.  We start with the definition of the flat norm in our setting

\begin{definition}[\textsc{Flat Norm}]\label{def:flat}
For $\nu\in\mathrm{M}(\Omega)$ we define
\begin{equation}\label{eq:flat}
	\|\nu\|_{\mathrm{F}_p}:=\sup\left\{\int_\Omega\varphi\dif\nu \ :\ \varphi\in C_c^\infty(\Omega),\ |\nabla\varphi(x)|_q\le 1 \text{ for all } x\in\Omega\right\}.
\end{equation}
\end{definition}

Recall that $D=D(\Omega)$ is the constant of the Poincar\'{e} inequality in the proof of \Cref{prop:divsurj} so that for any $\varphi \in C_c^\infty(\Omega)$, we observe the Poincar\'{e} inequality $
\sup_{x\in\Omega}|\varphi(x)| \le D \sup_{x\in\Omega}|\nabla \varphi|_q $ for all $\varphi \in C_c^\infty(\Omega)$.

\begin{lemma}\label{lem:flat}
	The following hold true
	\begin{enumerate}[label=(\roman*)]
		\item[$\mathrm{(i)}$] The map $\nu\mapsto\|\nu\|_{\mathrm{F}_p}$ is a norm on $\mathrm{M}(\Omega)$ and we observe that
		\begin{equation*}
			\|\nu\|_{\mathrm{F}_p}\le D\|\nu\|_{\mathrm{M}},
		\end{equation*}
		for all $\nu\in\mathrm{M}(\Omega)$.
		\item[	\emph{$\mathrm{(ii)}$ }] For every $\nu\in\mathrm{M}(\Omega)$,
		\begin{equation}\label{eq:flatBeckmann}
			\|\nu\|_{\mathrm{F}_p}=\min\left\{\|\bm{\Theta}\|_{\mathrm{M}_p}\ :\ \bm{\Theta}\in\mathrm{DM}(\Omega),\ \div\bm{\Theta}=\nu\right\},
		\end{equation}
		and the minimum is attained.
		\item[$\mathrm{(iii)}$] Let $c\geq 0$ and $w\in W_0^{1,\infty}(\Omega)$ with $|\nabla w|_q\le c$ a.e. in $\Omega$. Then, $\|w\|_{L^\infty}\le cD$, and
		\begin{equation}\label{eq:flatLip}
			\left|\int_\Omega w\dif\nu\right|\le c\,\|\nu\|_{\mathrm{F}_p}\qquad\text{for all }\nu\in\mathrm{M}(\Omega).
		\end{equation}
		\item[$\mathrm{(iv)}$] $\mathrm{(a)}$ If $\lambda_n\rightharpoonup\lambda^*$ in $\mathrm{M}(\Omega)$, then
		\begin{equation*}
			\|\lambda_n-\lambda^*\|_{\mathrm{F}_p}\to 0, \quad \text{ as } n\to\infty.
		\end{equation*}
		$\mathrm{(b)}$ Conversely, if $\sup_n\|\lambda_n\|_{\mathrm{M}}<\infty$ and $\|\lambda_n-\lambda^*\|_{\mathrm{F}_p}\to 0$, then $\lambda_n\rightharpoonup\lambda^*$ in $\mathrm{M}(\Omega)$.
		\item[$(\mathrm{v})$] A bounded sequence $\{\lambda_n\}$ in $\mathrm{M}(\Omega)$ satisfies $\lambda_n\rightharpoonup\lambda^*$ if and only if there exist a sequence $\{\bm{\Theta}_n\}$ in $\mathrm{DM}(\Omega)$ for which
		\begin{equation*}
			\div\,\bm{\Theta}_n=\lambda_n-\lambda^* \quad \text{ and }\quad  \|\bm{\Theta}_n\|_{\mathrm{M}_p}\to 0 \text{ as } n\to\infty.
		\end{equation*}
	\end{enumerate}
\end{lemma}

\begin{proof}

	\emph{$\mathrm{(i)}$ } Denote by $B_1$ the following set of
	\begin{equation*}
		B_1=\{\varphi\in C_c^\infty(\Omega): \text{ with } |\nabla\varphi(x)|_q\le1  \text { for all } x\in\Omega\}.
	\end{equation*}
For $\varphi\in B_1$ the Poincar\'{e} inequality gives $\|\varphi\|_{L^\infty}\le D$, so $|\int_\Omega\varphi\dif\nu|\le D\|\nu\|_{\mathrm{M}}$. Since $\|\cdot\|_{\mathrm{F}_p}$ is a supremum of linear functionals over the symmetric set $B_1$, it is a seminorm. If $\|\nu\|_{\mathrm{F}_p}=0$, then $\int_\Omega\varphi\dif\nu=0$ for all $\varphi\in C_c^\infty(\Omega)$ after a re-scaling argument, and the density of $C_c^\infty(\Omega)$ in $C_0(\Omega)$ yields $\nu=0$.

	\emph{$\mathrm{(ii)}$ } Let $\bm{\Theta}\in\mathrm{DM}(\Omega)$ with $\div\bm{\Theta}=\nu$. For $\varphi\in B_1$, by \eqref{eq:divm} and H\"{o}lder's inequality,
	\begin{equation*}
		\int_\Omega\varphi\dif\nu=-\int_\Omega\nabla\varphi\cdot\dif\bm{\Theta}\le\int_\Omega|\nabla\varphi|_q\dif|\bm{\Theta}|_p\le\|\bm{\Theta}\|_{\mathrm{M}_p},
	\end{equation*}
	so that $\|\nu\|_{\mathrm{F}_p}$ is bounded above by the infimum in \eqref{eq:flatBeckmann}. The next step relies heavily on the surjectivity of the divergence Operator. Conversely, consider the functional $L(\nabla\varphi):=-\int_\Omega\varphi\dif\nu$ on the space $V(\Omega)$ from the proof of \Cref{prop:divsurj},
\begin{equation*}
    V(\Omega) := \left\{ \nabla \varphi : \varphi \in C_c^\infty(\Omega) \right\} \subset C_0(\Omega)^N,
\end{equation*}
	endowed with the norm $\|\nabla\varphi\|_{L^\infty_q}=\sup_{x\in\Omega}|\nabla\varphi(x)|_q$. Since $B_1$ is symmetric, the norm of $L$ coincides with the definition of the flat norm $\|L\|=\|\nu\|_{\mathrm{F}_p}$. The Hahn--Banach extension $\widetilde{L}$ of $L$ to $C_0(\Omega)^N$ with $\|\widetilde{L}\|=\|L\|$ is represented, by the Riesz Representation Theorem and \eqref{eq:TVmu}, by some $\widetilde{\bm{\Theta}}\in\mathrm{M}(\Omega)^N$ with $\|\widetilde{\bm{\Theta}}\|_{\mathrm{M}_p}=\|\nu\|_{\mathrm{F}_p}$, and evaluating $\widetilde{L}$ at $\nabla\varphi$ shows $\div\;\widetilde{\bm{\Theta}}=\nu$, exactly as in the proof of \Cref{prop:divsurj}. Hence the infimum is attained and equals $\|\nu\|_{\mathrm{F}_p}$.

	$\mathrm{(iii)}$ The case $c=0$ is trivial, so let $c>0$. Then, due to \cite[Theorem 1]{MR3306389} (see also \cite{MR3710331}), there exist $w_k\in C_c^\infty(\Omega)$ with $|\nabla w_k|_q\le c$ in $\Omega$ and $w_k\to w$ uniformly in $\overline{\Omega}$ and in $W_0^{1,r}(\Omega)$ for any $1\leq r<+\infty$. Extending $w_k$ by zero and integrating along the segment $[z,x]\subset\mathbb{R}^N$ (which need not lie in $\overline{\Omega}$ if $\Omega$ is not convex) and using H\"{o}lder's inequality gives $|{w}_k(x)-{w}_k(z)|\le c|x-z|_p$, while the Poincar\'{e} inequality gives $\|w_k\|_{L^\infty}\le cD$; both properties pass to the uniform limit ${w}$ and then $w\in C_0(\Omega)$. Finally, $w_k/c\in B_1$, so $\int_\Omega w_k\dif\nu\le c\|\nu\|_{\mathrm{F}_p}$, and letting $k\to\infty$ (uniform convergence against a finite measure) and replacing $w$ by $-w$ gives \eqref{eq:flatLip}.

	\emph{$\mathrm{(iv)}$} $\mathrm{(a)}$ Assume $\lambda_n\rightharpoonup\lambda^*$ in $\mathrm{M}(\Omega)$. Since $\mathrm{M}(\Omega)$ is the dual of the Banach space $C_0(\Omega)$, the uniform boundedness principle yields $l_0:=\sup_n\|\lambda_n\|_{\mathrm{M}}<\infty$. Let $\{\varphi_n\}$ in $B_1$ be such that
	\begin{equation*}
		\|\lambda_n-\lambda^*\|_{\mathrm{F}_p}\leq 2 \int_\Omega \varphi_n \dif \,(\lambda_n-\lambda^*)
	\end{equation*}
	and consider the subsequences $\{\varphi_{n_j}\}$ and $\{\lambda_{n_j}\}$ such that
	\begin{equation*}
		\limsup_{n\to\infty}\|\lambda_n-\lambda^*\|_{\mathrm{F}_p}\leq 2 \lim_{j\to\infty} \int_\Omega \varphi_{n_j} \dif \,(\lambda_{n_j}-\lambda^*).
	\end{equation*}
	By the Arzel\`{a}--Ascoli theorem (the $\varphi_n$, extended by zero, are bounded by $D$ and $1$-Lipschitz with respect to $|\cdot|_p$), a further subsequence (not relabelled) of $\{\varphi_{n_j}\}$ converges uniformly to some $\varphi^*\in C(\overline{\Omega})$ vanishing on $\partial\Omega$, so that $\varphi^*|_\Omega\in C_0(\Omega)$. Given that
		\begin{align*}
			\int_\Omega \varphi_{n_j} \dif \,(\lambda_{n_j}-\lambda^*)&\leq  \int_\Omega \varphi^* \dif \,(\lambda_{n_j}-\lambda^*)+ \int_\Omega (\varphi_{n_j} -\varphi^*) \dif \,(\lambda_{n_j}-\lambda^*)\\
			&\leq  \int_\Omega \varphi^* \dif \,(\lambda_{n_j}-\lambda^*)+ \|\varphi_{n_j} -\varphi^*\|_{L^\infty}(l_0+\|\lambda^*\|_{\mathrm{M}})
		\end{align*}
		and $\lambda_n\rightharpoonup\lambda^*$ in $\mathrm{M}(\Omega)$, the right hand side goes to zero, and then $\|\lambda_n-\lambda^*\|_{\mathrm{F}_p}\to 0$.

		$\mathrm{(b)}$ Suppose that $\sup_{n\in \mathbb{N}}\|\lambda_n\|_{\mathrm{M}}<\infty$ and $\|\lambda_n-\lambda^*\|_{\mathrm{F}_p}\to 0$.  Let $\phi\in C_0(\Omega) $ be arbitrary and, by the  density of $C_c^\infty(\Omega)$ in $C_0(\Omega)$, select $\varphi\in C_c^\infty(\Omega)$ so that
		\begin{equation*}
			\|\phi-\varphi\|_{L^\infty}\leq \frac{\epsilon}{\|\lambda^*\|_{\mathrm{M}}+\sup_{n\in \mathbb{N}}\|\lambda_n\|_{\mathrm{M}}}.
		\end{equation*}
		Then,
		\begin{align*}
			\left|\int_\Omega\phi\dif\,(\lambda_n-\lambda^*)\right|&\leq \left|\int_\Omega(\phi-\varphi)\dif\,(\lambda_n-\lambda^*)\right|+\left|\int_\Omega\varphi\dif\,(\lambda_n-\lambda^*)\right|\\
			&\leq \epsilon+\|\nabla\varphi\|_{L^\infty_q}\|\lambda_n-\lambda^*\|_{\mathrm{F}_p}
		\end{align*}
so that $\lambda_n\rightharpoonup\lambda^*$.

\emph{$\mathrm{(v)}$} This follows by a combination of \emph{$\mathrm{(iv)}$} and \emph{$\mathrm{(ii)}$}.
\end{proof}

\subsection{The Stability Results}

We are now in position to establish a stability theorem for the problems in question. We focus on the perturbation of solutions to both problems, and to both objective functionals $\mathcal{P}(u;\lambda)$ and $\mathcal{K}(\bm{\mu};\lambda)$ given by
that is, for $u\in \mathbf{K}_q$
\begin{equation*}
	\mathcal{P}(u;\lambda) = \frac{1}{2}\int_{\Omega} | u(x) |^2 \,
		\mathrm{d} x - \int_{\Omega} u(x) \, \mathrm{d} \lambda(x)
\end{equation*}
and for $\mathrm{div}\, \bm{\mu} - \lambda \in L^2(\Omega)$
    \begin{equation*}
        \mathcal{K}(\bm{\mu};\lambda) =
            \frac{1}{2} \int_{\Omega} \left| \mathrm{div}\, \bm{\mu} - \lambda \right|^2 \, \mathrm{d}x  + \gamma \| \bm{\mu} \|_{\mathrm{M}_p},
    \end{equation*} and $\mathcal{K}(\bm{\mu};\lambda) := +\infty$ otherwise. Further, in the next theorem we use the following: $\omega_N$ is the volume of the unit ball of $\mathbb{R}^N$ and, as in the proof of \Cref{lem:y-integral},
\begin{equation*}
	c_p := \max \{ |h|_p : h \in \mathbb{R}^N, \ |h|_2 \le 1 \}.
\end{equation*}

From now until the end of the paper we assume that $\{\lambda_n\}$ is a sequence in $\mathrm{M}(\Omega)$ and $\lambda^*\in\mathrm{M}(\Omega)$ (both arbitrary) such that
	\begin{equation*}
		\lambda_n\rightharpoonup\lambda^* \quad\text{ in }\mathrm{M}(\Omega),
	\end{equation*}
	as $n\to\infty$. Further, for each $n\in\mathbb{N}$, let $\bm{\mu}_n\in\mathcal{S}(\lambda_n)$ be a solution of \eqref{meas:prob4} and $u_n\in \mathbf{K}_q$ the unique solution of \eqref{eq:Pprime}, both with $\lambda$ replaced by $\lambda_n$, and let $u^*\in \mathbf{K}_q$ be the unique solution of \eqref{eq:Pprime} with $\lambda$ replaced by $\lambda^*$.  In addition, note that due to (iv) in \Cref{lem:flat}
\begin{equation*}
	\|\lambda_n-\lambda^*\|_{\mathrm{F}_p}\to0
\end{equation*}
	as $n\to\infty$. We can establish our first stability result concerning problem \eqref{eq:Pprime} establishing rates of convergence of $u_n-u^*\to 0$.

	\begin{theorem}[\textsc{Stability of solutions to \eqref{eq:Pprime}}]\label{thm:stabPstar}
For every $n\in\mathbb{N}$,
		\begin{equation}\label{eq:stabL2}
			\|u_n-u^*\|_{L^2}\le\left(2\gamma\,\|\lambda_n-\lambda^*\|_{\mathrm{F}_p}\right)^{1/2}
		\end{equation}
		and
		\begin{equation}\label{eq:stabLinf}
			\|u_n-u^*\|_{L^\infty}\le\left(\frac{2^{2N+3}\,c_p^N\,\gamma^{N+1}}{\omega_N}\,\|\lambda_n-\lambda^*\|_{\mathrm{F}_p}\right)^{\frac{1}{N+2}}.
		\end{equation}
		In particular, $u_n\to u^*$ in $L^2(\Omega)$ and uniformly in $\overline{\Omega}$, and $u_n\weak u^*$ in $W^{1,\infty}(\Omega)$.
\end{theorem}

\begin{proof}
	As stated before, note that due to $\lambda_n\rightharpoonup\lambda^*$, by (iv) on \Cref{lem:flat}, $\|\lambda_n-\lambda^*\|_{\mathrm{F}_p}\to 0$ and $l_0:=\sup_n\|\lambda_n\|_{\mathrm{M}}<\infty$. Also by (iii) in \Cref{lem:flat}, $\mathbf{K}_q\subset C_0(\Omega)$ and $\|u\|_{L^\infty}\le\gamma D$ for all $u\in \mathbf{K}_q$, so that $\mathcal{P}(\,\cdot\,;\lambda)$ is finite on $\mathbf{K}_q$ for every $\lambda\in\mathrm{M}(\Omega)$.

We show first \eqref{eq:stabL2}. Let $\lambda\in\mathrm{M}(\Omega)$ and let $u_\lambda$ be the minimizer of $\mathcal{P}(\,\cdot\,;\lambda)$ over $\mathbf{K}_q$. For $v\in \mathbf{K}_q$ and $t\in(0,1]$ we have $u_\lambda+t(v-u_\lambda)\in \mathbf{K}_q$ and
	\begin{equation*}
		0\le\mathcal{P}(u_\lambda+t(v-u_\lambda);\lambda)-\mathcal{P}(u_\lambda;\lambda)=t\left[(u_\lambda,v-u_\lambda)-\int_\Omega(v-u_\lambda)\dif\lambda\right]+\frac{t^2}{2}\|v-u_\lambda\|_{L^2}^2.
	\end{equation*}
	Dividing by $t$ and letting $t\downarrow0$ shows that the bracket is nonnegative; evaluating the identity at $t=1$ then gives the quadratic growth condition
	\begin{equation}\label{eq:qgrowth}
		\mathcal{P}(v;\lambda)-\mathcal{P}(u_\lambda;\lambda)\ge\frac12\|v-u_\lambda\|_{L^2}^2\qquad\text{for all }v\in \mathbf{K}_q.
	\end{equation}
	Using the definition of $\mathcal{P}(\cdot;\cdot)$, applying \eqref{eq:qgrowth} with $(\lambda,v)=(\lambda_n,u^*)$ and with $(\lambda,v)=(\lambda^*,u_n)$ and adding both inequalities (here we use $u_{\lambda_n}:=u_n$ and $u_{\lambda^*}:=u^*$), all quadratic terms cancel on the left hand side and we obtain
	\begin{equation*}
		\|u_n-u^*\|_{L^2}^2\le\int_\Omega(u_n-u^*)\dif\,(\lambda_n-\lambda^*).
	\end{equation*}
	Since $u_n-u^*\in W_0^{1,\infty}(\Omega)$ and $|\nabla(u_n-u^*)|_q\le2\gamma$ a.e.\ in $\Omega$, then \eqref{eq:flatLip} with $c=2\gamma$ yields \eqref{eq:stabL2}.

	Now we show \eqref{eq:stabLinf}. Let $w:=u_n-u^*$ and $M:=\|w\|_{L^\infty}>0$ (otherwise there is nothing to prove). By (iii) in \Cref{lem:flat}, we have $|{w}(x)-{w}(z)|\le 2\gamma|x-z|_p\le L|x-z|_2$, where $L:=2\gamma c_p$. Hence $|{w}|$ attains its maximum $M$ at some $x_0\in\Omega$, and with $r:=M/(2L)$ we have $| {w}(x)|>M/2>0$ for $|x-x_0|_2<r$; in particular $B(x_0,r)\subset\Omega$. Consequently,
	\begin{equation*}
		\|w\|_{L^2}^2\ge\int_{B(x_0,r)}|w|^2\dif x\ge\frac{M^2}{4}\,\omega_N r^N=\frac{\omega_N\,M^{N+2}}{2^{N+2}L^N},
	\end{equation*}
	and combining this with \eqref{eq:stabL2} gives \eqref{eq:stabLinf}. Finally, $\{\nabla u_n\}$ is bounded in $L^\infty(\Omega)^N$ and $\nabla u_n\to\nabla u^*$ in the sense of distributions, hence $u_n\weak u^*$ in $W^{1,\infty}(\Omega)$.
\end{proof}

The previous result in addition to the strong duality consequence in \Cref{cor:extremal} provide the following convergence result involving the optimal values, that is $\lambda\mapsto \mathcal{P}(u_\lambda;\lambda)$ and $\lambda\mapsto \mathcal{K}(\bm{\mu}_\lambda;\lambda)$. In fact, we are able to identify rates of convergence based using flat norms.

\begin{proposition}[\textsc{Stability of the Optimal Values}]
	 For every $n\in\mathbb{N}$, define the optimal value differences for  \eqref{meas:prob4} and \eqref{eq:Pprime} as
	 \begin{equation*}
	 	\Delta_n\mathcal{K}:=\left|\min_{\bm{\mu}\in\mathrm{DM}(\Omega)}\mathcal{K}(\bm{\mu};\lambda_n)-\min_{\bm{\mu}\in\mathrm{DM}(\Omega)}\mathcal{K}(\bm{\mu};\lambda^*)\right|\quad\&\quad 	 	\Delta_n\mathcal{P}:=\left|\min_{u\in \mathbf{K}_q}\mathcal{P}(u;\lambda_n)-\min_{u\in \mathbf{K}_q}\mathcal{P}(u;\lambda^*)\right|,
	 \end{equation*}
	 respectively. Then,
		\begin{equation*}
			\Delta_n\mathcal{K}
			=\Delta_n\mathcal{P}
			\le\gamma\,\|\lambda_n-\lambda^*\|_{\mathrm{F}_p}.
		\end{equation*}
\end{proposition}

\begin{proof}
	For every $u\in \mathbf{K}_q$, \eqref{eq:flatLip} with $c=\gamma$ yields
	\begin{equation*}
		\left|\mathcal{P}(u;\lambda_n)-\mathcal{P}(u;\lambda^*)\right|=\left|\int_\Omega u\dif\,(\lambda_n-\lambda^*)\right|\le\gamma\|\lambda_n-\lambda^*\|_{\mathrm{F}_p}.
	\end{equation*}
	Note that two functionals that differ uniformly on $\mathbf{K}_q$ by at most $\gamma\|\lambda_n-\lambda^*\|_{\mathrm{F}_p}$ have minima over $\mathbf{K}_q$ that differ by at most the same amount. The equality of the two differences  is \Cref{thm:StrongDual}, applied with data $\lambda_n$ and with data $\lambda^*$.
\end{proof}

Finally, we have a result concerning the stability of solutions to \eqref{meas:prob4}.

\begin{theorem}[\textsc{Stability of Solutions to \eqref{meas:prob4}}]\label{thm:stabP}
	Under the standing assumptions above, the following hold:
	\begin{enumerate}[label=(\alph*)]
		\item[$\mathrm{(i)}$] \textsc{(Stability of the divergences $\{\div \bm{\mu}_n\}$).} Let $\bm{\mu}^*\in\mathcal{S}(\lambda^*)$ be arbitrary. Then
		\begin{equation*}
			\div\bm{\mu}_n-\lambda_n\ \to\ \div\bm{\mu}^*-\lambda^* \quad\text{ in } L^2(\Omega)\text{ and in }L^\infty(\Omega).
		\end{equation*}
		Further,
		\begin{equation*}
			\|\div\bm{\mu}_n-\div\bm{\mu}^*\|_{\mathrm{F}_p}\to0,
		\end{equation*}
		and $\div\bm{\mu}_n\rightharpoonup\div\bm{\mu}^*$ in $\mathrm{M}(\Omega)$. If, in addition, $\lambda_n \stackrel{\mathrm{nw}}{\longrightarrow} \lambda^*$ (resp.\ $\lambda_n\to\lambda^*$), then
		\begin{equation*}
			\div\bm{\mu}_n \stackrel{\mathrm{nw}}{\longrightarrow} \div\bm{\mu}^*,
		\end{equation*}
		 (resp.\ $\div\bm{\mu}_n\to\div\bm{\mu}^*$).
		 \item[$\mathrm{(ii)}$] \textsc{(Stability of $\{\bm{\mu}_n\}$).} The sequence $\{\bm{\mu}_n\}$ satisfies $\|\bm{\mu}_n\|_{\mathrm{M}_p}\le D\sup_{k\in \mathbb{N}}\|\lambda_k\|_{\mathrm{M}}$ and
		\begin{equation}\label{eq:normconv}
			\|\bm{\mu}_n\|_{\mathrm{M}_p}\to\|\bm{\mu}^*\|_{\mathrm{M}_p}=\frac{1}{\gamma}\left(\int_\Omega u^*\dif\lambda^*-\|u^*\|_{L^2}^2\right)\qquad\text{for every }\bm{\mu}^*\in\mathcal{S}(\lambda^*).
		\end{equation}
		Every subsequence of $\{\bm{\mu}_n\}$ has a further subsequence $\{\bm{\mu}_{n_k}\}$ with
		\begin{equation*}
			\bm{\mu}_{n_k}\rightharpoonup\hat{\bm{\mu}} \quad\text{ in }\mathrm{M}(\Omega)^N\qquad\text{for some}\quad \hat{\bm{\mu}}\in\mathcal{S}(\lambda^*),
		\end{equation*}
		and along any such subsequence $\bm{\mu}_{n_k} \stackrel{\mathrm{nw}}{\longrightarrow} \hat{\bm{\mu}}$. If \eqref{meas:prob4} with data $\lambda^*$ has a unique solution $\bm{\mu}^*$, then the whole sequence satisfies $\bm{\mu}_n \stackrel{\mathrm{nw}}{\longrightarrow} \bm{\mu}^*$.
	\end{enumerate}
\end{theorem}

\begin{proof}
$\mathrm{(i)}$ By \Cref{cor:extremal}, applied with data $\lambda_n$ and $\lambda^*$,
	\begin{equation}\label{eq:divrep}
		\div\bm{\mu}_n=\lambda_n-u_n\dif x\qquad\text{and}\qquad\div\bm{\mu}^*=\lambda^*-u^*\dif x.
	\end{equation}
	Hence $\div\bm{\mu}_n-\lambda_n=-u_n\to-u^*=\div\bm{\mu}^*-\lambda^*$ in $L^2(\Omega)$ and in $L^\infty(\Omega)$ by \Cref{thm:stabPstar}. Moreover,
	\begin{equation}\label{eq:divdecomp}
		\div\bm{\mu}_n-\div\bm{\mu}^*=(\lambda_n-\lambda^*)-(u_n-u^*)\dif x,
	\end{equation}
	where $\|(u_n-u^*)\dif x\|_{\mathrm{M}}=\|u_n-u^*\|_{L^1}\le|\Omega|^{1/2}\|u_n-u^*\|_{L^2}\to0$. Together with (i) in \Cref{lem:flat}, this gives $\|\div\bm{\mu}_n-\div\bm{\mu}^*\|_{\mathrm{F}_p}\le\|\lambda_n-\lambda^*\|_{\mathrm{F}_p}+D\|u_n-u^*\|_{L^1}\to0$. Further, since $\|\div\bm{\mu}_n\|_{\mathrm{M}}\le l_0+\gamma D|\Omega|\text{, where } l_0:=\sup_n\|\lambda_n\|_{\mathrm{M}}$, (iv) in \Cref{lem:flat} yields $\div\bm{\mu}_n\rightharpoonup\div\bm{\mu}^*$ in $\mathrm{M}(\Omega)$. We are left to prove that if $\{\lambda_n-\lambda^*\}$ converges to zero in the narrow or the norm sense, then $\{\div\bm{\mu}_n\}$ improves its convergence accordingly: As the absolutely continuous part $\{(u_n-u^*)\dif x\}$ converges to zero in norm, then by \eqref{eq:divdecomp}, $\{\div\bm{\mu}_n\}$ inherits narrow (resp.\ norm) convergence from $\{\lambda_n\}$.

	\vspace{.25cm}

	$\mathrm{(ii)}$ We separate the proof of this item in steps for the sake of clarity.

	 \emph{Step 1: Convergence of the norms of $\bm{\mu}_n$.} Let $\lambda\in\mathrm{M}(\Omega)$, $\bm{\mu}\in\mathcal{S}(\lambda)$ and $u_\lambda$ be the solution of \eqref{eq:Pprime} with data $\lambda$. By \Cref{thm:StrongDual}, $\mathcal{K}(\bm{\mu};\lambda)=-\mathcal{P}(u_\lambda;\lambda)$, and by \Cref{cor:extremal} we have that $u_\lambda=\lambda-\div\:\bm{\mu}_\lambda$ so that  $ \mathcal{K}(\bm{\mu};\lambda)=\frac12\|u_\lambda\|_{L^2}^2+\gamma\|\bm{\mu}\|_{\mathrm{M}_p}$. Therefore
	\begin{equation}\label{eq:normid}
		\gamma\|\bm{\mu}\|_{\mathrm{M}_p}=\int_\Omega u_\lambda\dif\lambda-\|u_\lambda\|_{L^2}^2\qquad\text{for all }\bm{\mu}\in\mathcal{S}(\lambda).
	\end{equation}
	In particular, all elements of $\mathcal{S}(\lambda^*)$ have the same norm, and $\gamma\|\bm{\mu}_n\|_{\mathrm{M}_p}\le\|u_n\|_{L^\infty}\|\lambda_n\|_{\mathrm{M}}\le\gamma Dl_0$. Moreover,
	\begin{equation*}
		\left|\int_\Omega u_n\dif\lambda_n-\int_\Omega u^*\dif\lambda^*\right|\le l_0\|u_n-u^*\|_{L^\infty}+\left|\int_\Omega u^*\dif\,(\lambda_n-\lambda^*)\right|\le l_0\|u_n-u^*\|_{L^\infty}+\gamma\|\lambda_n-\lambda^*\|_{\mathrm{F}_p},
	\end{equation*}
	where we have used \Cref{lem:flat} (iii). The right hand side tends to zero by \Cref{thm:stabPstar}. Since also $\|u_n\|_{L^2}\to\|u^*\|_{L^2}$, we have that \eqref{eq:normid} yields \eqref{eq:normconv}.

	\emph{Step 2: Cluster points of $\{\bm{\mu}_n\}$ are solutions.} Since $\{\bm{\mu}_n\}$ is bounded in $\mathrm{M}(\Omega)^N$, every subsequence has a further subsequence $\{\bm{\mu}_{n_k}\}$ with $\bm{\mu}_{n_k}\rightharpoonup\hat{\bm{\mu}}$ in $\mathrm{M}(\Omega)^N$ for some $\hat{\bm{\mu}}\in\mathrm{M}(\Omega)^N$; see \cite[Proposition 4.2.2]{attouch2014variational}. For $\varphi\in C_c^\infty(\Omega)$, by part (i) and \eqref{eq:divrep},
	\begin{equation*}
		\int_\Omega\nabla\varphi\cdot\dif\hat{\bm{\mu}}=\lim_{k\to\infty}\int_\Omega\nabla\varphi\cdot\dif\bm{\mu}_{n_k}=-\lim_{k\to\infty}\int_\Omega\varphi\dif\,\div\bm{\mu}_{n_k}=-\int_\Omega\varphi\dif\lambda^*+\int_\Omega\varphi\, u^*\dif x,
	\end{equation*}
	that is, $\hat{\bm{\mu}}\in\mathrm{DM}(\Omega)$ with $\div\hat{\bm{\mu}}=\lambda^*-u^*\dif x$, and in particular $\div\hat{\bm{\mu}}-\lambda^*=-u^*\in L^2(\Omega)$. By \eqref{eq:TVmu}, the norm $\|\cdot\|_{\mathrm{M}_p}$ is weakly lower semicontinuous, so for any $\bm{\mu}^*\in\mathcal{S}(\lambda^*)$, using \eqref{eq:normconv},
	\begin{equation*}
		\mathcal{K}(\hat{\bm{\mu}};\lambda^*)=\frac12\|u^*\|_{L^2}^2+\gamma\|\hat{\bm{\mu}}\|_{\mathrm{M}_p}\le\frac12\|u^*\|_{L^2}^2+\gamma\liminf_{k\to\infty}\|\bm{\mu}_{n_k}\|_{\mathrm{M}_p}=\frac12\|u^*\|_{L^2}^2+\gamma\|\bm{\mu}^*\|_{\mathrm{M}_p}=\mathcal{K}(\bm{\mu}^*;\lambda^*).
	\end{equation*}
	Hence $\hat{\bm{\mu}}\in\mathcal{S}(\lambda^*)$ and, by \eqref{eq:normconv}, $\|\bm{\mu}_{n_k}\|_{\mathrm{M}_p}\to\|\hat{\bm{\mu}}\|_{\mathrm{M}_p}$.

	\emph{Step 3: Narrow convergence of a subsequence of $\{\bm{\mu}_n\}$.} Note that $\bm{\mu}_{n_k}\rightharpoonup\hat{\bm{\mu}}$ in $\mathrm{M}(\Omega)^N$ and $\|\bm{\mu}_{n_k}\|_{\mathrm{M}_p}\to\|\hat{\bm{\mu}}\|_{\mathrm{M}_p}$ implies that the subsequence $\{\bm{\mu}_{n_k}\}$ is tight. First note that for any open set $U\subset \Omega$
	\begin{equation*}
		|\hat{\bm{\mu}}|_p(U)\leq \liminf_{k\to\infty} |\bm{\mu}_{n_k}|_p(U).
	\end{equation*}
	Let $U$ be precompact (so that $\overline{U}\subset \Omega$), and then given that $|\bm{\mu}_{n_k}|_{p}(\Omega)\to|\hat{\bm{\mu}}|_{p}(\Omega)$ we have that
	\begin{equation*}
		\limsup_{k\to\infty} |\bm{\mu}_{n_k}|_{p}(\Omega\setminus{\overline{U}})\leq \lim_{k\to\infty}|\bm{\mu}_{n_k}|_{p}(\Omega)-\liminf_{k\to\infty} |\bm{\mu}_{n_k}|_{p}( U) \le|\hat{\bm{\mu}}|_{p}(\Omega\setminus U).
	\end{equation*}  
	Choose $U$ accordingly to make the right hand side smaller than $\epsilon$; thus $\{\bm{\mu}_{n_k}\}$ is tight. To conclude, let $\phi\in C_b(\Omega)^N$ and $\chi\in C_c(\Omega)$ with $0\le\chi\le1$ and $\chi=1$ on $\overline{U}$. Then $\int_\Omega\chi\phi\cdot\dif\bm{\mu}_{n_k}\to\int_\Omega\chi\phi\cdot\dif\hat{\bm{\mu}}$, while
	\begin{equation*}
		\limsup_{k\to\infty}\left|\int_\Omega(1-\chi)\phi\cdot\dif\,(\bm{\mu}_{n_k}-\hat{\bm{\mu}})\right|\le\sup_{x\in\Omega}|\phi(x)|_q\,\limsup_{k\to\infty}\Big(|\bm{\mu}_{n_k}|_p(\Omega\setminus\overline{U})+|\hat{\bm{\mu}}|_p(\Omega\setminus U)\Big)\le2\epsilon\sup_{x\in\Omega}|\phi(x)|_q .
	\end{equation*}
	As $\epsilon>0$ is arbitrary, $\bm{\mu}_{n_k}\stackrel{\mathrm{nw}}{\longrightarrow}\hat{\bm{\mu}}$ (this is the standard fact that weak convergence plus tightness gives narrow convergence; cf.\ \cite[Theorem 8.6.2 and Theorem 8.6.7]{bogachev_vol2}).

	\emph{Step 4: Uniqueness.} If $\mathcal{S}(\lambda^*)=\{\bm{\mu}^*\}$, then $\bm{\mu}_n \stackrel{\mathrm{nw}}{\longrightarrow} \bm{\mu}^*$ by a standard argument.
\end{proof}

\begin{remark}\label{rem:stability}
	A few comments on \Cref{thm:stabP} are in order.
   By \Cref{lem:flat}, for bounded sequences, weak convergence $\lambda_n\rightharpoonup\lambda^*$ is equivalent to the existence of $\bm{\Theta}_n\in\mathrm{DM}(\Omega)$ with $\div\bm{\Theta}_n=\lambda_n-\lambda^*$ and $\|\bm{\Theta}_n\|_{\mathrm{M}_p}\to0$. This is the same device used in the proof of \Cref{thm:StrongDual} for perturbations $\theta_n\to0$ in norm, and shows that the weak topology of \Cref{def:Weak} is the natural one for the pair \eqref{meas:prob4}--\eqref{eq:Pprime}.

		\emph{Mass may be lost at the boundary.} Weak convergence in the sense of \Cref{def:Weak} does not preserve total mass, and the theorem is consistent with the homogeneous Dirichlet condition: if $\lambda_n=\delta_{x_n}$ with $x_n\to\bar{x}\in\partial\Omega$, then $\lambda_n\rightharpoonup0$, $\|\lambda_n\|_{\mathrm{F}_p}=\mathrm{dist}_p(x_n,\mathbb{R}^N\setminus\Omega)\to0$, and hence $u_n\to0$ uniformly while $\bm{\mu}_n \stackrel{\mathrm{nw}}{\longrightarrow} 0$ (the unique solution of \eqref{meas:prob4} with $\lambda^*=0$ is $\bm{\mu}^*=0$). In terms of the sand pile, material poured close to the boundary leaves the domain.
	\end{remark}

\FloatBarrier
\bibliographystyle{abbrv}
\bibliography{references}

\end{document}